\documentclass[11pt]{amsart}

\usepackage[T1]{fontenc}
\usepackage{lmodern}
\usepackage{graphicx}
\usepackage{mathrsfs}
\usepackage{color}
\usepackage{amssymb}
\usepackage{amsmath}
\usepackage{mathtools}
\usepackage{enumerate}
\usepackage[margin=1.4in]{geometry}
\usepackage[hyperindex,breaklinks,colorlinks=true,
  linkcolor=blue,citecolor=blue,urlcolor=blue]{hyperref}
\usepackage{microtype}
\hypersetup{pdftitle={Finite index Free Boundary CMC Hypersurfaces},
  pdfauthor={Jia Li and Weipeng Ruan}}

\newtheorem{theorem}{Theorem}[section]
\newtheorem{proposition}[theorem]{Proposition}
\newtheorem{lemma}[theorem]{Lemma}
\newtheorem{corollary}[theorem]{Corollary}
\theoremstyle{definition}

\theoremstyle{definition}

\DeclareMathOperator{\Ric}{Ric}
\DeclareMathOperator{\Sec}{Sec}
\DeclareMathOperator{\Rm}{Rm}
\DeclareMathOperator{\biRic}{biRic}
\DeclareMathOperator{\Hess}{Hess}
\DeclareMathOperator{\Vol}{Vol}
\DeclareMathOperator{\Capop}{Cap}
\DeclareMathOperator{\ind}{ind}
\DeclareMathOperator{\supp}{supp}

\DeclareMathOperator{\divg}{div}
\DeclareMathOperator{\tr}{tr}
\DeclareMathOperator{\Id}{Id}

\newtheorem*{Ackn}{Acknowledgements}

\newtheorem*{AI}{AI Usage Statement}

\newcommand{\R}{\mathbb{R}}
\newcommand{\B}{\mathbb{B}}
\newcommand{\Sp}{\mathbb{S}}
\newcommand{\Hy}{\mathbb{H}}

\newcommand{\T}{\mathcal{T}}
\newcommand{\eps}{\varepsilon}

\title[Compactness of Finite index free boundary CMC hypersurfaces]{Compactness of Finite index Free Boundary CMC Hypersurfaces}
\author{Jia Li}
\address{School of Mathematical Sciences, Xiamen University, 361005 Xiamen, P. R. China}
\email{lijiamath@stu.xmu.edu.cn}
\author{Weipeng Ruan}
\address{School of Mathematical Sciences, Xiamen University, 361005 Xiamen, P. R. China}
\email{ruanwp@stu.xmu.edu.cn}
\date{}

\begin{document}

\begin{abstract}
In this paper, we prove that any complete two-sided finite index free boundary minimal hypersurface in the Euclidean unit ball $\B^{n+1}$ is compact for $3\leq n\leq 6$. Consequently, there is no complete two-sided stable free boundary minimal hypersurface in $\B^{n+1}$ for $3\leq n\leq 6$. Moreover, we show that there is no complete two-sided stable free boundary minimal hypersurface in a bounded smooth uniformly convex domain $\Omega\subset\R^{n+1}$ for $n=3,4,5$. Additionally, we establish compactness theorems for complete free boundary constant mean curvature hypersurfaces of finite Morse index in Riemannian manifolds $(N^{n+1}, \partial N)$, $n=3,4,5$, under suitable geometric conditions. For $3\leq n\leq 5$, our approach combines integral estimates for an equilibrium potential $G$ on a stable end with a Hardy-type argument. In $\B^7$, we further combine weighted integral estimates with Simons' identity and the contracted Bianchi identity to establish compactness.
\end{abstract}

\maketitle
\section{Introduction}
Stable minimal hypersurfaces play an important role in geometric analysis. In Euclidean space, the stable Bernstein problem asks whether any complete two-sided stable minimal hypersurface in $\R^{n+1}$ with $2\leq n\leq 6$ must be a hyperplane. For $n=2$, the problem was settled independently by Fischer--Colbrie--Schoen 
\cite{FCS80}, do Carmo--Peng \cite{doCarmoPeng}, and Pogorelov \cite{Pogorelov}. In recent years, the stable Bernstein problem has been completely resolved through the works of Chodosh--Li \cite{CL24,ChodoshLi}, Catino-Mastrolia-Roncoroni \cite{CMR24}, Chodosh--Li--Minter--Stryker \cite{CLMS26}, Mazet \cite{Maz24}, Hong--Li--Wang \cite{Hong-Li-Wang}. We also refer the reader to \cite{CCM26,HongWangRadial} for alternative proofs. These rigidity results, combined with blow-up arguments, yield curvature estimates for stable minimal hypersurfaces in more general Riemannian manifolds.

Besides rigidity, the compactness of complete stable minimal hypersurfaces is another important topic.
Schoen and Yau \cite{SY79a,SY79b} exploited the stability inequality together with the Gauss equation to study the topology of manifolds with positive scalar curvature. Subsequently, Schoen and Yau \cite{SY83} established an intrinsic diameter estimate for stable minimal surfaces in $3$--dimensional Riemannian manifolds whose scalar curvature is bounded below by a positive constant. In particular, every complete two-sided stable minimal surface in such a manifold is compact. Recently, Hu-Xu-Zhang \cite{Hu-Xu-Zhang2025} further proved that Schoen-Yau's diameter bound is sharp. In higher dimensions, Shen and Ye \cite{SY96} introduced bi-Ricci curvature and derived diameter estimates for stable minimal hypersurfaces of dimension at most four under a uniform positive lower bound on the ambient bi-Ricci curvature. Using a conformal method, Catino--Mastrolia--Roncoroni \cite{CMR24} proved that any complete two-sided finite index minimal hypersurface $M^{n}$, $n\leq 5$, is compact in complete manifolds $N^{n+1}$ with nonnegative sectional curvature and either uniformly positive bi-Ricci curvature or uniformly positive Ricci curvature. In the latter case, there are no complete two-sided stable minimal hypersurfaces of these dimensions.

These compactness questions extend naturally to complete finite index constant mean curvature (CMC) hypersurfaces. Lopez and Ros \cite{LR1989} proved that a complete CMC surface of finite Morse index immersed in $\R^3$ is either compact or a minimal surface with finite total curvature.
Later, Cheng \cite{Che06} proved that if a complete finite index CMC hypersurface $M$ in a complete Riemannian manifold $N$ with sectional curvature $\Sec_{N}\geq -\tau$, $\tau\geq 0$, satisfies $H^{2}\geq 10\tau$ when $n=3$ or $H^{2}>28\tau$ when $n=4$, then $M$ must be compact. These two constants were improved to $\frac{64}{7}$ in $\mathbb{H}^{4}$ and $\frac{700}{37}$ in $\mathbb{H}^{5}$ by Deng \cite{Deng2011}. 
More recently, Miranda \cite{Mir26} proved that every complete finite index immersed CMC hypersurface is either minimal or compact, provided that the ambient six-dimensional manifold is a Riemannian product of a closed manifold with non-negative sectional curvature and a Euclidean factor. Wang \cite{Wang26} used a unified Green's function approach to establish compactness theorems for complete two-sided finite index CMC hypersurfaces in sphere and hyperbolic spaces of dimension at most seven, under suitable mean curvature conditions in the hyperbolic case.

For stable free boundary minimal hypersurfaces, the compactness also depends on the geometry of the ambient boundary. For $n=2$, Carlotto and Franz \cite{CF20} established intrinsic diameter estimates for complete, connected two-sided embedded stable free boundary minimal surfaces, provided that $R_{N}\geq c_{0}>0$ and $H_{\partial N}\geq 0$ with no minimal components, or $R_{N}\geq 0$ and $H_{\partial N}\geq H_{0}>0$. In particular, such surfaces are compact. In higher dimensions, Wu \cite{Wu25} proved that there is no complete two-sided stable free boundary minimal immersion in the closed unit ball $\B^4$, and Hong--Wu \cite{HW26} extended this nonexistence result to $\B^5$ and $\B^6$. The argument of Hong--Wu uses the structure of ends, a conformal change of metric, and free boundary weighted $\mu$-bubbles to obtain almost linear volume growth estimates. 

In this paper, we investigate finite index free boundary minimal hypersurfaces in $\B^{n+1}$ and give an alternative proof of Hong--Wu's result \cite{HW26}. Moreover, we extend the compactness and nonexistence results to $n\leq 6$. Our first results are stated as follows.

\begin{theorem}\label{thm:ball7}
Let $3\leq n\leq 6$, and let $M^{n}$ be a connected, complete, two-sided free boundary finite index minimal hypersurface in $\B^{n+1}$. Then $M$ is compact.
\end{theorem}

The uniform convexity of the sphere forces the nonexistence of complete stable free boundary minimal hypersurfaces in $\B^{n+1}$. 

\begin{corollary}\label{cor:ball7}
There is no complete two-sided stable free boundary minimal hypersurface in $\B^{n+1}$ for $3\leq n\leq 6$.
\end{corollary}

It is natural to ask whether the nonexistence theorem remains valid in a general uniformly convex Euclidean domain, and whether the finite Morse index assumption alone suffices for compactness in such a domain.

The following theorem answers both questions in dimensions of $3\leq n\leq 5$.


 
\begin{theorem}\label{thm:eucl}
Let $n \in \{3, 4, 5\}$ and let $\Omega \subset \R^{n+1}$ be a bounded smooth uniformly convex domain. Then, any connected, complete, two-sided free boundary finite index minimal hypersurface is compact.
\end{theorem}
Consequently, the uniform convexity of $\partial\Omega$ gives the following nonexistence result.

\begin{corollary}\label{cor:stable}
Let $3\leq n\leq5$, and let $\Omega^{n+1}\subset\mathbb R^{n+1}$ be a bounded smooth uniformly convex domain. There is no complete two-sided stable free boundary minimal hypersurface in $\Omega$.
\end{corollary}


More generally, we establish compactness for finite index free boundary CMC hypersurfaces in Riemannian manifold $(N^{n+1}, \partial N)$ under the combination of bi-Ricci curvature and Ricci curvature conditions.

\begin{theorem}\label{thm:cmc34}
Let $n \in \{3, 4\}$ and let $(N^{n+1}, \partial N)$ be a complete Riemannian manifold with bounded geometry and weakly convex boundary. Let $M$ be a connected, complete, two-sided finite index free boundary CMC hypersurface in $N^{n+1}$. Suppose that
\begin{equation}\label{eq:gap_hyp}
  \Ric_N(\eta, \eta) + \frac{H^2}{n} \ge \delta_0 > 0,
\end{equation}
holds in $M$ and for every unit vector $X \in TM$,
\begin{equation}\label{eq:biric_hyp}
  \biRic_N(X, \eta) \ge \frac{n - 5}{4} H^2.
\end{equation}
Then $M$ is compact.
\end{theorem}

The corresponding conclusion for $n=5$ does not follow from the same curvature assumptions, as the example in Appendix~\ref{sec:endpoint} shows. We give a sufficient condition in terms of the weighted bi-Ricci curvature (see Section 2) and the constant mean curvature of the hypersurface.

\begin{theorem}\label{thm:cmc5}
Let $(N^6, \partial N)$ be a complete Riemannian manifold with bounded geometry and weakly convex boundary. Let $F : (M^5, \partial M) \to (N^6, \partial N)$ be a connected, complete, two-sided finite index free boundary CMC immersion satisfying $\Ric_N(\eta, \eta) + H^2/5 \ge \delta_0 > 0$. 
If there exists a fixed $\alpha \in (4/5, 1)$, such that the weighted bi-Ricci curvature $\biRic_{\alpha}$ satisfies 
\begin{equation}\label{eq:strict_spec}
    \biRic_{\alpha}(X,\eta)\geq \frac{1 - \alpha^2}{5\alpha - 4} H^2
    \qquad \text{for every unit } X \in TM,
\end{equation}
outside a compact set, then $M$ must be compact.
\end{theorem}



The approach developed in this paper is motivated by the recent work of Yan--Zhu \cite{YZ26}, who proved that a complete Riemannian manifold with nonnegative Ricci curvature and uniformly convex boundary must be compact. Their proof relies on the analysis of level sets of suitable harmonic functions satisfying the Neumann boundary condition. More precisely, they distinguish between the parabolic and nonparabolic cases, employing an Evans potential in the former and the minimal positive Neumann Green's function together with its associated Green distance in the latter. For applications of harmonic function and Green's function on complete manifolds and stable minimal hypersurfaces, we refer the reader to \cite{LT92,LW01,CL24,CMMR24,CCM26} for more details.

Inspired by their work, we investigate how this potential method can be adapted to the study of complete free boundary hypersurfaces. We note that the stability inequality yields a spectral gap, which enables us to construct a positive equilibrium potential $G$ satisfying the Neumann boundary condition along the free boundary. Consequently, there is no need to distinguish between the parabolic and nonparabolic cases. 


\subsection{Strategy of the proof}


Suppose that $M$ is noncompact and let $E$ be a stable end of $M$. First, we establish a Poincar\'e inequality, which follows from the curvature assumption \eqref{eq:gap_hyp} in the CMC setting. In the Euclidean minimal case, we obtain the same inequality by exploiting the boundary term in the stability inequality and the uniform convexity of $\partial\Omega$. This allows us to construct a positive harmonic function $G$ of finite Dirichlet energy satisfying the Neumann boundary condition along $\partial M\cap E$. 

Second, we establish the Schoen-Yau inequality based on Poincar\'e inequality as below:
\begin{equation}\label{eq:master_intro}
\begin{aligned}
&\gamma\int_E|\nabla G|^2\phi^2
+c\int_E\phi^2\bigl|\nabla|\nabla G|\bigr|^2\leq\int_E|\nabla G|^2|\nabla\phi|^2,
\end{aligned}
\end{equation}
where $\gamma>0$ and $c\geq1/4$. The key observation is that, by choosing
\begin{equation*}
\phi=G^{-1/2}\psi\bigl(-\log(G/s_0)\bigr),
\end{equation*}
the singular term arising from differentiation of $G^{-1/2}$ can be absorbed by the second term on the left-hand side of \eqref{eq:master_intro} whenever $c\geq1/4$. It is deduced by a divergence identity and $G$. Using the logarithmic gradient estimate $|\nabla G|\leq C_1 G$ and the conservation of flux, we can reduce \eqref{eq:master_intro} to a one-dimensional integral inequality, which yields a contradiction by choosing suitable cutoff functions.

The remaining part is to establish the required coefficients in \eqref{eq:master_intro}. For $n=3,4$, the coefficient $1/(n-1)$ in the Schoen--Yau inequality allows us to retain a positive zeroth-order term. When $n=5$, however, it coincides with the critical value. The curvature condition \eqref{eq:strict_spec} allows us to retain the critical gradient coefficient $1/4$ while obtaining a strictly positive zeroth-order term from the spectral gap. In the Euclidean minimal case, the trace-free property of the second fundamental form allows us to take $\alpha=4/5$. 

Finally, we treat complete finite index free boundary minimal hypersurfaces (FBMH) in $\mathbb{B}^{7}$ separately, since the coefficient $1/(n-1)$ arising from the refined Kato inequality falls below the critical value $1/4$ required in the preceding Hardy-type argument. To overcome this difficulty, we combine Simons' identity with the stability inequality to derive a weighted integral estimate for $|A|^4$. Together with the weighted integral estimates obtained from the Bochner formula, this enables us to establish a lower bound for the integral $\int_E \psi_L^2\langle A^2,\nabla^2 G\rangle\,dV$, which tends to $+\infty$ as $L\to\infty$. On the other hand, we use the contracted Bianchi identity and express the same integral in terms of the derivatives of the cutoff function $\psi_L$. The curvature bound and the flux identity imply that this integral is uniformly bounded independently of $L$, which yields a contradiction.

The rest of this paper is organized as follows. In Section~2, we recall some preliminaries and establish a uniform local volume lower bound and the Poincar\'e inequality. In Section~3, we establish the existence of the equilibrium potential $G$, derive its flux identity and logarithmic gradient estimate. In Section~4, we establish the Schoen--Yau inequality, whose coefficients depend on the dimension and curvature condition. In Section~5, we develop a Hardy-type argument and complete the proofs of the main compactness theorems for $n=3,4,5$. Section~6 is devoted to the compactness and nonexistence results for finite index free boundary minimal hypersurfaces in $\mathbb{B}^{7}$. Finally, in Appendix~A, we construct an example to show that the curvature conditions in Theorem~1.5 are insufficient to guarantee compactness in dimension five.

\section{Preliminaries}\label{sec:stab_gap}

Throughout the paper, we suppose that $M^n$ is a connected, smooth $n$-manifold with boundary $\partial M$, equipped with a globally defined unit normal $\eta$ along an immersion
\[
  F : (M^n, \partial M) \longrightarrow (N^{n+1}, \partial N)
\]
into a complete Riemannian $(n+1)$-manifold $N$ with smooth boundary $\partial N$. For notational convenience, we suppress $F$ in pullbacks, but all intrinsic quantities are defined on $M$. We adopt the following conventions in this paper:
\[
  A(X, Y) = \langle \overline{\nabla}_X \eta, Y \rangle, \qquad H = \tr_g A, \qquad A_{\partial N}(X, Y) = \langle \overline{\nabla}_X \nu_{\partial N}, Y \rangle,
\]
where $\nu_{\partial N}$ is the outward unit normal of $\partial N$. Weak convexity of $\partial N$ means $A_{\partial N} \ge 0$, and uniform convexity means $A_{\partial N} \ge \kappa g_{\partial N}$ for some $\kappa > 0$. Let $h_{\partial M}$ denote the second fundamental form of $\partial M$ in $M$ with respect to the outward unit conormal $\nu_{\partial M}$. We note that the outward unit conormal $\nu_{\partial M}$  coincides with $\nu_{\partial N}$ along $\partial M$, so $h_{\partial M}(X, Y) = A_{\partial N}(X, Y)$ for $X, Y \in T\partial M$.

 A complete two-sided immersed hypersurface $M$ in $N$ is called free boundary CMC if $M$ has constant mean curvature and $M$ meets $\partial N$ orthogonally along $\partial M$. From a variational viewpoint, we say that $M$ is stable if the inequality
\begin{align}\label{ine-2}
\int_{M}|\nabla\varphi|^{2}\geq \int_{M}(|A|^{2}+\Ric_{N}(\eta,\eta))\varphi^{2}+\int_{\partial M}A_{\partial N}(\eta,\eta)\varphi^{2}
\end{align}
holds for any $\varphi\in C_c^\infty(M)$. We denote the Jacobi operator by $J=\Delta_{M}+|A|^{2}+\Ric_{N}(\eta,\eta)$. The associated free boundary Jacobi quadratic form $Q$ is defined by
\begin{equation}\label{eq:jacobi}
  Q(f, f) = \int_M |\nabla f|^2 \, dV - \int_M \bigl(|A|^2 + \Ric_N(\eta,\eta)\bigr) f^2 \, dV - \int_{\partial M} A_{\partial N}(\eta,\eta) f^2 \, d\sigma, \qquad f \in C^\infty_c(M).
\end{equation}
The Morse index $\operatorname{ind}(M)$ is defined as the maximal dimension of a subspace of $C_c^\infty(M)$ on which the quadratic form $Q$ is negative definite. Equivalently, for any smooth exhaustion $\{D_i\}$ of $M$,
$ \operatorname{ind}(M)
    =\sup_i\operatorname{ind}(D_i),
$
where $\operatorname{ind}(D_i)$ denotes the number of negative eigenvalues of $-J$, counted with multiplicity, subject to the Dirichlet boundary condition on $\partial D_i\setminus\partial M$ and the Robin boundary condition on $\partial D_i\cap\partial M$. In other words, $M$ is stable if $\ind(D_i)=0$ for every $i$.

We say that $(N^{n+1}, \partial N)$ has \emph{bounded geometry} if $\partial N$ admits a uniform normal collar and a positive intrinsic injectivity radius, the interior injectivity radius is uniformly positive away from this collar, and the ambient curvature tensor and $A_{\partial N}$ have uniformly bounded covariant derivatives of every order. 

With curvature tensor defined by $\Sec_N(X, Y) = \Rm_N(X, Y, Y, X)$, Shen-Ye \cite{SY96} introduced the bi-Ricci curvature on orthonormal pairs $X, \eta \in TN$ which is defined by
\[
  \biRic(X, \eta) = \Ric_N(X, X) + \Ric_N(\eta, \eta) - \Sec_N(X, \eta).
\]
In order to resolve the stable Bernstein theorem in $\mathbb{R}^{6}$, Mazet \cite{Maz24} introduced the weighted bi-Ricci curvature $\biRic_{\alpha}$ as follows:
\[
  \biRic_{\alpha}(X, \eta) = \Ric_N(X, X) + \alpha\Ric_N(\eta, \eta) - \Sec_N(X, \eta).
\]

\begin{lemma}\label{lem:gauss}
Let $M^n$ be an immersed hypersurface in a Riemannian manifold $N^{n+1}$. Then, for any unit tangent vector $X\in TM$, the following inequalities hold.
\begin{enumerate}
\item[(a)] If $M$ is a minimal hypersurface in
    $\mathbb{R}^{n+1}$, then
    \begin{equation}\label{eq:gauss_minimal}
        \Ric_M(X,X)
        \geq -\frac{n-1}{n}|A|^2.
    \end{equation}
    \item[(b)] 
    \begin{equation*}
        \Ric_M(X,X)+|A|^2+\Ric_N(\eta,\eta)
        \geq
        \operatorname{biRic}_N(X,\eta)
        +\frac{5-n}{4}H^2.
    \end{equation*}
    \item[(c)] If $n=5$, then for any $\alpha\in(4/5,1)$,
    \begin{align*}
        &\Ric_M(X,X)
        +\alpha\bigl(|A|^2+\Ric_N(\eta,\eta)\bigr)
        \geq\biRic_{\alpha}(X,\eta)-\frac{1-\alpha^2}{5\alpha-4}H^2.
    \end{align*}
\end{enumerate}
\end{lemma}
\begin{proof}
Fix a point $p\in M$ and choose an orthonormal basis $\{e_1,\ldots,e_n\}$ of $T_pM$ such that $e_1=X$. With respect to this basis, the second fundamental form can be written as
\begin{equation*}
    A=
    \begin{pmatrix}
        t & z^{\mathsf T}\\
        z & C
    \end{pmatrix},
\end{equation*}
where $t=A(X,X)$, $z\in\mathbb{R}^{n-1}$, and $C$ is a symmetric $(n-1)\times(n-1)$ matrix. Since $\operatorname{tr}C=H-t$, the Cauchy--Schwarz inequality implies
\begin{equation*}
    |C|^2\geq
    \frac{(\operatorname{tr}C)^2}{n-1}
    =\frac{(H-t)^2}{n-1}.
\end{equation*}
Moreover, we have
\begin{equation*}
    |A|^2=t^2+2|z|^2+|C|^2,
    \qquad
    |A(X,\cdot)|^2=t^2+|z|^2.
\end{equation*}
By the Gauss equation,
\begin{align*}
    \Ric_M(X,X)
    ={}&
    \Ric_N(X,X)-\operatorname{Sec}_N(X,\eta)+HA(X,X)-|A(X,\cdot)|^2.
\end{align*}
\textit{Proof of (a).} We refer the reader to \cite[Lemma 9]{LiXia} for more details.
\textit{Proof of (b).}
By the preceding identities and
$|C|^2\geq (H-t)^2/(n-1)$, we obtain
\begin{align*}
    &\Ric_M(X,X)+|A|^2+\Ric_N(\eta,\eta)\\
    &=\biRic_N(X,\eta)+Ht+|z|^2+|C|^2\\
    &\geq\biRic_N(X,\eta)+Ht+\frac{(H-t)^2}{n-1}\\
    &=\biRic_N(X,\eta)
    +\frac{1}{n-1}
    \left(t+\frac{n-3}{2}H\right)^2
    +\frac{5-n}{4}H^2\\
    &\geq\biRic_N(X,\eta)+\frac{5-n}{4}H^2.
\end{align*}
\smallskip
\noindent
\textit{Proof of (c).}
Since $n=5$ and $\alpha\in(4/5,1)$, we have
$2\alpha-1>0$, $5\alpha-4>0$, and
$|C|^2\geq (H-t)^2/4$.
It follows from the Gauss equation that
\begin{align*}
    &\Ric_M(X,X)
    +\alpha\bigl(|A|^2+\Ric_N(\eta,\eta)\bigr)\\
    &=\biRic_\alpha(X,\eta)
    +Ht+(\alpha-1)t^2+(2\alpha-1)|z|^2+\alpha|C|^2\\
    &\geq\biRic_\alpha(X,\eta)
    +Ht+(\alpha-1)t^2+\frac{\alpha}{4}(H-t)^2\\
    &=\biRic_\alpha(X,\eta)
    +\frac{5\alpha-4}{4}
    \left(t+\frac{2-\alpha}{5\alpha-4}H\right)^2
    -\frac{1-\alpha^2}{5\alpha-4}H^2\\
    &\geq\biRic_\alpha(X,\eta)
    -\frac{1-\alpha^2}{5\alpha-4}H^2.
\end{align*}
This completes the proof.
\end{proof}

Let $E \subset M$ be an unbounded connected component with compact inner boundary $\Gamma_D$ and free boundary portion $\Gamma_N = \overline{E} \cap \partial M$. Let $\T(E)$ denote the space of compactly supported
$W^{1,2}$ functions on $E$ that vanish near $\Gamma_D$ but need not vanish on $\Gamma_N$.

\subsection{Uniform local volume noncollapse}
First, we prove that every unbounded component of $M$ has infinite volume, adapting \cite[Theorem~2.12]{HW26} to bounded ambient geometry and bounded mean curvature.

\begin{lemma}[Uniform volume noncollapse]\label{lem:noncollapse}
Let $F : (M^n, \partial M) \to (N^{n+1}, \partial N)$ be a complete free boundary immersion with $|H| \le H_0$, where $(N, \partial N)$ has bounded geometry. There exist constants $\rho_0, V_0 > 0$, depending only on $n$, $H_0$, and the ambient bounded-geometry constants, such that
\begin{equation}\label{eq:noncollapse}
  \Vol B_M(p, \rho) \ge V_0\rho^n \qquad (p \in M,\; 0<\rho\leq\rho_0).
\end{equation}
Consequently, every unbounded connected component of $M$ has infinite volume.
\end{lemma}

\begin{proof}
First, fix a boundary point $p\in\partial M$ and choose
Fermi coordinates $x=(x',x_{n+1})$ centered at $F(p)$
such that $\partial N=\{x_{n+1}=0\}$ and
$\bar{g}(0)=g_{\mathrm{Euc}}$.
The bounded geometry of $N$ guarantees a uniform chart
radius and uniform $C^1$ bounds on the metric coefficients.
Define the radial vector field
\begin{equation*}
    X=\sum_{a=1}^{n+1}x_a\partial_{x_a},
\end{equation*}
which is tangent to $\partial N$ along the boundary
and vanishes at $F(p)$.
Since $F$ preserves curve lengths, for sufficiently
small $r>0$, the image $F(B_M(p,r))$ is contained in
the coordinate neighborhood.
Comparing coordinate and metric lengths along curves
joining $p$ to $y$, we obtain
\begin{equation*}
    |X(F(y))|
    \leq d_M(p,y)\bigl(1+Cd_M(p,y)\bigr).
\end{equation*}
Moreover, since
\begin{equation*}
    \overline{\nabla}_{\partial_{x_b}}X
    =
    \partial_{x_b}
    +\sum_{a,c=1}^{n+1}
    x_a\overline{\Gamma}_{ba}^{c}\partial_{x_c},
\end{equation*}
the uniform bounds on the Christoffel symbols give
\begin{equation*}
    \|\overline{\nabla}X-\Id\|(F(y))
    \leq Cd_M(p,y),
\end{equation*}
where $C>0$ is independent of $p$.

Let $X^\top$ denote the tangential component of $X$
along the immersion $F$. Using the bound on the mean
curvature, we obtain
\begin{align*}
    \divg_M X^\top
    &=
    \sum_{i=1}^n
    \langle\overline{\nabla}_{e_i}X,e_i\rangle
    -H\langle X,\eta\rangle\\
    &\geq n-C_1r
    \qquad\text{on }B_M(p,r).
\end{align*}
Furthermore, the free boundary condition implies that
\begin{equation*}
    \langle X^\top,\nu_{\partial M}\rangle
    =
    \langle X,\nu_{\partial N}\rangle=0
\end{equation*}
along the portion of $\partial M$ contained in the
coordinate neighborhood.

Let $d_p=d_M(p,\cdot)$ and
$V_p(r)=\Vol B_M(p,r)$.
Consider the Lipschitz cutoff function
$\zeta_{r,\eps}(d_p)$, where $\zeta_{r,\eps}$ is
equal to $1$ on $[0,r]$, decreases linearly from $1$
to $0$ on $[r,r+\eps]$, and vanishes on
$[r+\eps,\infty)$.
Taking $r+\eps$ sufficiently small and applying the
divergence theorem to the compactly supported vector
field $\zeta_{r,\eps}(d_p)X^\top$, we obtain
\begin{align*}
    \bigl(n-C_1(r+\eps)\bigr)V_p(r)&\leq
    \int_M\zeta_{r,\eps}(d_p)
    \divg_M X^\top\,dV\\
    &=
    -\int_M
    \left\langle
        \nabla\bigl(\zeta_{r,\eps}(d_p)\bigr),
        X^\top
    \right\rangle dV\\
    &\leq
    \frac{1}{\eps}
    \int_{B_M(p,r+\eps)\setminus B_M(p,r)}
    |X^\top|\,dV\\
    &\leq
    \frac{(r+\eps)\bigl(1+C_2(r+\eps)\bigr)}{\eps}
    \bigl(V_p(r+\eps)-V_p(r)\bigr).
\end{align*}
Since $|\nabla d_p|=1$ almost everywhere in the interior
away from $p$, the coarea formula implies that $V_p$
is locally absolutely continuous.
Letting $\eps\to0^+$, we obtain for almost every
$r\in(0,r_0)$ that
\begin{equation*}
    \frac{V_p'(r)}{V_p(r)}
    \geq
    \frac{n-C_1r}{r(1+C_2r)}
    \geq \frac{n}{r}-C_3,
\end{equation*}
where $r_0,C_3>0$ are independent of $p$.
Integrating this inequality and using
\begin{equation*}
    \lim_{r\to0^+}\frac{V_p(r)}{r^n}
    =\frac{\omega_n}{2},
\end{equation*}
we conclude that
\begin{equation}\label{eq:bdry_ball}
    V_p(r)\geq
    \frac{\omega_n}{2}e^{-C_3r}r^n
    \qquad
    (p\in\partial M,\;0<r<r_0).
\end{equation}

Next, when $p\in M\setminus\partial M$, for $r<d_M(p,\partial M)$, we choose an interior coordinate chart and consider the
radial vector field
\begin{equation*}
    Y=\sum_{a=1}^{n+1}
    \bigl(x_a-x_a(F(p))\bigr)\partial_{x_a}.
\end{equation*}
The same estimates for $Y$ hold uniformly, using the metric at $F(p)$ as the reference inner product. Since
\begin{equation*}
    \lim_{r\to0^+}\frac{V_p(r)}{r^n}
    =\omega_n,
\end{equation*}
this yields
$
    V_p(r)\geq cr^n
$
for
$0<r<\min\{r_0,d_M(p,\partial M)\}$,
where $c>0$ is independent of $p$.
By continuity of $V_p$, the estimate also holds at the upper endpoint.

Now fix $p\in M$ and $0<\rho\leq r_0$.
If $d_M(p,\partial M)\geq\rho/2$, the preceding
interior estimate gives
\begin{equation*}
    \Vol B_M(p,\rho)
    \geq\Vol B_M(p,\rho/2)
    \geq c\left(\frac{\rho}{2}\right)^n.
\end{equation*}
Otherwise, there exists $y\in\partial M$ such that $d_M(p,y)<\rho/2$. Since
$
    B_M(y,\rho/2)\subset B_M(p,\rho),
$
it follows from \eqref{eq:bdry_ball} that
\begin{equation*}
    \Vol B_M(p,\rho)
    \geq\Vol B_M(y,\rho/2)
    \geq
    \frac{\omega_n}{2}e^{-C_3\rho/2}
    \left(\frac{\rho}{2}\right)^n.
\end{equation*}
Combining the two cases, we prove that  \eqref{eq:noncollapse} holds
with $\rho_0=r_0$ and a uniform constant $V_0>0$.

Finally, let $E$ be an unbounded connected component outside a compact smooth domain, with compact inner boundary $\Gamma_D$. Fix $\rho=\rho_0$. By completeness, closed metric neighborhoods of compact subsets of $M$ are compact. Hence we may inductively choose a sequence $\{p_j\}\subset E$ such that
\begin{equation*}
    d_M(p_j,\Gamma_D)>2\rho,
    \qquad
    d_M(p_i,p_j)>3\rho
    \quad\text{for }i\neq j.
\end{equation*}
The balls $B_M(p_j,\rho)$ are therefore pairwise
disjoint and contained in $E$. Consequently,
\begin{equation*}
    \Vol(E)
    \geq
    \sum_{j=1}^{\infty}\Vol B_M(p_j,\rho)
    \geq
    \sum_{j=1}^{\infty}V_0\rho^n
    =\infty.
\end{equation*}
This completes the proof.
\end{proof}

We next establish the Poincar\'e inequality for free boundary minimal hypersurfaces in uniformly convex domains of $\mathbb{R}^{n+1}$.

\begin{proposition}\label{prop:bdry_gap}
Let $M^{n}$ be a free boundary minimal immersed hypersurface in a bounded smooth domain $\Omega \subset \R^{n+1}$ with $A_{\partial\Omega} \ge \kappa g_{\partial \Omega}$ ($\kappa > 0$). Fix $x_0 \in \Omega$ and set $R_\Omega = \sup_{x \in \overline{\Omega}} |x - x_0|$. For every stable end $E$ and $f \in \T(E)$, we have the following inequality:
\begin{equation}\label{eq:bdry_gap}
  \int_E |\nabla f|^2 \, dV \ge \delta_\Omega \int_E f^2 \, dV, \qquad \delta_\Omega = \frac{n/2}{R_\Omega/\kappa + 2 R_\Omega^2 / n} > 0.
\end{equation}
\end{proposition}

\begin{proof}
 By the stability inequality and uniform convexity, we have 
\begin{equation}\label{eq:df_bf}
  \int_E |\nabla f|^2\,dV \ge \int_E |A|^2 f^2\,dV + \kappa \int_{\Gamma_N} f^2\,d\sigma \ge \kappa \int_{\Gamma_N} f^2\,d\sigma.
\end{equation}
Let $X = F - x_0$, $\divg_M X^\top = n$. For smooth $f \in \T(E)$, we apply the divergence theorem to $f^2 X^\top$,
\[
  n \int_E f^2\,dV = \int_{\Gamma_N} f^2 \langle X, \nu_{\partial M} \rangle \, d\sigma - 2 \int_E f \langle X^\top, \nabla f \rangle \, dV.
\]
Using $|X| \le R_\Omega$  and Young's inequality
 $$2 R_\Omega \left(\int_E f^2\,dV\right)^{1/2} \left(\int_E |\nabla f|^2\,dV\right)^{1/2} \le \frac{n}{2} \int_E f^2\,dV + \frac{2 R_\Omega^2}{n} \int_E |\nabla f|^2\,dV,$$ we obtain
\[
  \frac{n}{2} \int_E f^2\,dV \le \left(\frac{R_\Omega}{\kappa} + \frac{2 R_\Omega^2}{n}\right) \int_E |\nabla f|^2\,dV,
\]
which is \eqref{eq:bdry_gap}. Density in $W^{1,2}$ extends the estimate to all $f \in \T(E)$.
\end{proof}

\section{Equilibrium Potential Function and Gradient Bound}\label{sec:potential}
In this section, we mainly establish the existence of the equilibrium potential function $G$ and derive some estimates on stable ends of $M$, which will be used in the proofs of main theorems.
\subsection{Existence of the equilibrium potential}
 Let $E_0$ be an unbounded connected component of $M\setminus K$. We choose an unbounded connected domain $E$ with
$\overline{E}\subset E_0$ such that its inner boundary
$
    \Gamma_D=\overline{\partial E\setminus\partial M}
$
is a nonempty compact smooth hypersurface with boundary meeting $\partial M$ orthogonally. 

We denote by $\Gamma_N=\overline{E}\cap\partial M$ and set $\mathcal C=\Gamma_D\cap\Gamma_N$. Let $H_D^1(E)$ be the closure in $H^1(E)$ of the space of smooth functions compactly supported in $\overline{E}$ and vanishing in a neighborhood of $\Gamma_D$. 

We define the capacity of $E$ by
\begin{equation*}
    \operatorname{Cap}(E)
    =
    \inf\left\{
    \int_E|\nabla u|^2\,dV:
    u\in W_c^{1,2}(\overline{E}),\
    0\leq u\leq1,\
    u=1\text{ near }\Gamma_D
    \right\},
\end{equation*}
where $W_c^{1,2}(\overline{E})$ denotes the space of functions in $W^{1,2}(E)$ with compact support in $\overline{E}$.

\begin{proposition}\label{prop:potential}
Suppose that $\operatorname{Vol}(E)=\infty$ and that there exists a constant $\delta_E>0$ such that
\begin{equation*}
    \delta_E\int_E\varphi^2\,dV
    \leq\int_E|\nabla\varphi|^2\,dV
\end{equation*}
for every $\varphi\in\T(E)$. Then there exists a unique equilibrium potential $G\in H^1(E)$ satisfying
\begin{equation}\label{eq:potential}
    \Delta G=0\quad\text{in }E,
    \qquad
    G=1\quad\text{on }\Gamma_D,
    \qquad
    \partial_{\nu_{\partial M}}G=0
    \quad\text{on }\Gamma_N\setminus\mathcal C.
\end{equation}
Moreover, $G$ is smooth up to the boundary away from $\mathcal C$, continuous on $\overline{E}$, and satisfies
\begin{equation}\label{eq:potential_energy}
    0<G<1\quad\text{on }\overline{E}\setminus\Gamma_D,
    \qquad
    0<\int_E|\nabla G|^2\,dV
    =\operatorname{Cap}(E)<\infty.
\end{equation}
\end{proposition}

\begin{proof}
By density, the assumed Poincar\'e inequality extends to all functions in $H_D^1(E)$. In particular,
\begin{equation*}
    \delta_E\int_E v^2\,dV
    \leq\int_E|\nabla v|^2\,dV
    \qquad\text{for every }v\in H_D^1(E).
\end{equation*}
Consequently, the bilinear form
$
    a(v,z)=\int_E\langle\nabla v,\nabla z\rangle\,dV
$
defines an inner product on $H_D^1(E)$ whose induced norm is equivalent to the $H^1$ norm.

Choose $h\in C_c^\infty(\overline{E})$ such that $h=1$ in a neighborhood of $\Gamma_D$. By the Riesz representation theorem, there exists a unique $v\in H_D^1(E)$ satisfying
\begin{equation*}
    a(v,z)=-a(h,z)
    \qquad\text{for every }z\in H_D^1(E).
\end{equation*}
Set $G=h+v$, then $G\in H^1(E)$ has trace $1$ on $\Gamma_D$ and satisfies
\begin{equation*}
    \int_E\langle\nabla G,\nabla z\rangle\,dV=0
    \qquad\text{for every }z\in H_D^1(E).
\end{equation*}
Thus $G$ is a weak solution of \eqref{eq:potential}. Furthermore, for every $z\in H_D^1(E)$, we have
\begin{equation}\label{eq:energy_minimizer}
    \int_E|\nabla(G+z)|^2\,dV
    =
    \int_E|\nabla G|^2\,dV
    +\int_E|\nabla z|^2\,dV.
\end{equation}
Hence $G$ is the unique minimizer of the Dirichlet energy in $h+H_D^1(E)$.

Since the truncation
\begin{equation*}
    T(G)=\min\{1,\max\{0,G\}\}
\end{equation*}
belongs to $h+H_D^1(E)$ and satisfies
\begin{equation*}
    \int_E|\nabla T(G)|^2\,dV
    \leq\int_E|\nabla G|^2\,dV,
\end{equation*}
the uniqueness of the minimizer yields $T(G)=G$. Hence $0\leq G\leq1$ almost everywhere in $E$.

Standard regularity for elliptic equations implies that $G$ is smooth up to the boundary away from $\mathcal C$. To establish continuity at $\mathcal C$, we fix $p\in\mathcal C$ and choose boundary normal coordinates $(x',t)$ near $p$ such that $t\geq0$ and $\partial M=\{t=0\}$. In these coordinates, the metric satisfies $g_{\alpha t}=0$ for $\alpha=1,\ldots,n-1$.

By the Neumann boundary condition, we extend $G-1$ and the metric coefficients evenly across $\{t=0\}$. By testing the original weak formulation with the symmetrization of a test function, we see that the even extension satisfies a uniformly elliptic equation in divergence form across the interface, with locally Lipschitz coefficients and homogeneous Dirichlet data on the reflected Dirichlet boundary. Since $\Gamma_D$ meets $\partial M$ orthogonally, the reflected Dirichlet boundary is locally of class $C^{1,1}$. The boundary H\"older estimate \cite[Theorem~8.27]{GT83} therefore implies that
\begin{equation*}
    \lim_{\substack{x\to p\\x\in E}}G(x)=1.
\end{equation*}
Thus $G$ extends continuously to $\overline{E}$.

Since $\operatorname{Vol}(E)=\infty$ and $G\in L^2(E)$, we have $G\not\equiv1$. Moreover, the boundary condition on $\Gamma_D$ implies that $G\not\equiv0$. The strong maximum principle and the Hopf boundary point
lemma, together with the homogeneous Neumann boundary condition on $\Gamma_N\setminus\mathcal C$, yield
\begin{equation*}
    0<G<1
    \qquad\text{on }\overline{E}\setminus\Gamma_D.
\end{equation*}
In particular,
\begin{equation*}
    0<\int_E|\nabla G|^2\,dV<\infty.
\end{equation*}

It remains to show that the Dirichlet energy of $G$ equals $\operatorname{Cap}(E)$. Since every admissible function in the definition of $\operatorname{Cap}(E)$ belongs to $h+H_D^1(E)$, the minimizing property of $G$ gives
\begin{equation*}
    \int_E|\nabla G|^2\,dV
    \leq\operatorname{Cap}(E).
\end{equation*}
Conversely, since $G-h\in H_D^1(E)$, there exists a sequence $\{v_j\}$ of smooth functions compactly supported
in $\overline{E}$ and vanishing near $\Gamma_D$ such that
\begin{equation*}
    v_j\longrightarrow G-h
    \qquad\text{in }H^1(E).
\end{equation*}
Then $T(h+v_j)$ is admissible in the definition of $\operatorname{Cap}(E)$, and hence
\begin{equation*}
    \begin{aligned}
        \operatorname{Cap}(E)
        &\leq\int_E|\nabla T(h+v_j)|^2\,dV\\
        &\leq\int_E|\nabla(h+v_j)|^2\,dV\longrightarrow\int_E|\nabla G|^2\,dV.
    \end{aligned}
\end{equation*}
Combining the preceding inequalities completes the proof.
\end{proof}
The next proposition extracts exact flux conservation directly from the weak harmonic equation on $H^1_D(E)$, without requiring $\lim_{x \to \infty} G(x) = 0$ or compactness of level sets.

\begin{proposition}\label{prop:flux}
Let $G$ be the equilibrium potential and set $\Capop(E) = \int_E |\nabla G|^2 \, dV \in (0, \infty)$. Then for every $0 < s_1 < s_2 < 1$,
\begin{equation}\label{eq:band_energy}
  \int_{\{s_1 < G < s_2\}} |\nabla G|^2 \, dV = (s_2 - s_1)\Capop(E),
\end{equation}
and consequently, for almost every $s \in (0, 1)$,
\begin{equation}\label{eq:exact_flux}
  \int_{\{G = s\}} |\nabla G| \, d\sigma = \Capop(E).
\end{equation}
In particular, $\inf_E G = 0$.
\end{proposition}

\begin{proof}
Define a finite Borel measure $\mu$ on $(0, 1)$ by $\mu(B) = \int_{G^{-1}(B)} |\nabla G|^2 \, dV$. For any $\zeta \in C^\infty_c((0, 1))$, we have $|\zeta(G)| \le C_\zeta G$ and $|\nabla \zeta(G)| \le C_\zeta |\nabla G|$, so $\zeta(G) \in H^1_D(E)$. Testing $a(G, z) = 0$ with $z = \zeta(G)$ yields
\[
  0 = \int_E \zeta'(G) |\nabla G|^2 \, dV = \int_{(0, 1)} \zeta'(s) \, d\mu(s).
\]
Thus the distributional derivative of $\mu$ vanishes on $(0, 1)$, forcing $\mu = C_\mu \, ds$ for a constant $C_\mu$. Since $0 < G < 1$ on $\overline{E} \setminus \Gamma_D$, the total mass is $\mu((0, 1)) = \int_E |\nabla G|^2$, so $C_\mu = \Capop(E)$ and \eqref{eq:band_energy} follows. By the coarea formula, $\mu((s_1, s_2)) = \int_{s_1}^{s_2} (\int_{\{G=s\}} |\nabla G|\,d\sigma)\,ds$, so the Lebesgue differentiation theorem yields \eqref{eq:exact_flux}. Finally, $\mu((0, s)) = s\Capop(E) > 0$ for every $s > 0$, whence $\inf_E G = 0$.
\end{proof}

\subsection{Curvature control and intrinsic gradient bound}
We next establish the curvature bound $|A| \le C_0$  via blow-up and the stable Bernstein theorems, and then deduce $|\nabla G| \le C_1 G$ directly by an intrinsic Li--Yau maximum principle on the weakly convex boundary $\Gamma_N$.

\begin{proposition}\label{prop:curv}
Let $n \in \{3, 4, 5, 6\}$ and let $F : (M^n, \partial M) \to (N^{n+1}, \partial N)$ be a complete, two-sided free boundary CMC hypersurface, where $N$ has bounded geometry and weakly convex boundary. Assume that $M$ is stable outside a compact subset $K\subset M$, then there exist a compact set $K_1 \supset K$ and a finite constant $C_0 > 0$ such that
\begin{equation}\label{eq:ext_curv}
  |A| \le C_0 \qquad \text{and} \qquad \Ric_M \ge -C_0 g \qquad \text{on } M \setminus K_1.
\end{equation}
\end{proposition}

\begin{proof}
Suppose by contradiction that $|A|$ is unbounded on $M \setminus K$. Enlarge $K$ to a nonempty compact set, choose $y_j \in M \setminus K$ with $d_M(y_j, K) \ge j$ and $|A|(y_j) \ge j$. Set $r_j = j/2$ and let $p_j$ maximize $(r_j - d_M(y_j, x))|A|(x)$ on the compact ball $\overline{B}_M(y_j, r_j)$. Let $\ell_j = r_j - d_M(y_j, p_j)$ and $\tau_j = |A|(p_j)$, maximality yields $\tau_j \ell_j \ge j^2/2 \to \infty$, $\tau_j \ge j \to \infty$, and $|A| \le 2\tau_j$ on $B_M(p_j, \ell_j/2) \subset M \setminus K$. Rescaling the ambient metric by $\tau_j^2$, we have
\[
  |A_j|(p_j) = 1, \qquad |A_j| \le 2 \text{ on } B_{g_j}(p_j, \tau_j \ell_j/2), \qquad H_j = H/\tau_j \to 0.
\]

Since $N$ has bounded geometry, we may choose interior normal coordinates or boundary Fermi coordinates near $F(p_j)$ such that the rescaled ambient metrics converge smoothly on compact subsets to the Euclidean metric on $\R^{n+1}$ or $\R^{n+1}_+$. Indeed, after passing to a subsequence, the rescaled distance from $F(p_j)$ to $\partial N$ either tends to infinity or remains bounded. In the latter case we center the Fermi chart at the nearest boundary point. Since $F$ preserves curve lengths, each fixed-radius intrinsic ball about $p_j$ in the rescaled metric maps into the chosen chart for all large $j$.

As in \cite[Appendix~C]{CLS26} and \cite[Lemma~3.1]{Wu23}, we use pointed graphical compactness on these intrinsic balls. The uniform bound on $|A_j|$ gives local graphs of uniform size on individual sheets, using half-graphs in Fermi coordinates near $\partial M$ by orthogonality. The CMC equation and the free boundary condition give uniform higher derivative bounds on smaller graphs by interior and boundary elliptic estimates. A diagonal subsequence thus converges smoothly on compact subsets to a complete minimal immersion $F_\infty:\Sigma_\infty\to\R^{n+1}$ with $|A_\infty|(p_\infty)=1$, possibly with free boundary on a hyperplane. The unit normals converge locally along the same subsequence, and stability passes to the limit by transporting compactly supported tests to the approximating immersions. If the limit has boundary, Schwarz reflection across the hyperplane gives a smooth complete two-sided minimal immersion. It is stable since the stability inequalities for the restrictions of a test function to the two halves add up to the stability inequality on the double. For $n \in \{3, 4, 5, 6\}$, the stable Bernstein theorems \cite{CL24, CLMS26, Maz24,Hong-Li-Wang} force $A_\infty \equiv 0$, contradicting $|A_\infty|(p_\infty) = 1$.

Thus $|A| \le C_0$ outside a compact set $K_1$. Since the ambient sectional curvature and $H$ are bounded, the Gauss equation immediately yields $\Ric_M \ge -C_0 g$ on $M \setminus K_1$, after enlarging $C_0$ if necessary.
\end{proof}

Because $\partial M$ is weakly convex ($h_{\partial M} = A_{\partial N}|_{T\partial M} \ge 0$) in all our theorems, the classical Li--Yau maximum principle \cite{LY86} gives $|\nabla G| \le C_1 G$ directly from \eqref{eq:ext_curv}.

\begin{proposition}\label{prop:grad}
Let $n \in \{3, 4, 5, 6\}$ and let $F : (M^n, \partial M) \to (N^{n+1}, \partial N)$ be a complete, two-sided free boundary CMC hypersurface, where $N$ has bounded geometry and weakly convex boundary. Assume that $G$ is
the equilibrium potential constructed in
Proposition~\ref{prop:potential}. Then there exist constants $s_0\in(0,1)$ and
$C_1=C_1(n,C_0)>0$ such that
\begin{equation*}
    \{0<G<s_0\}
    \subset \{x\in E:d_M(x,K_1\cup\Gamma_D)>2\}
\end{equation*}
and
\begin{equation}\label{eq:grad_bound}
    |\nabla G|\leq C_1G
    \qquad\text{on }\{0<G<s_0\}.
\end{equation}
\end{proposition}

\begin{proof}
Set
\begin{equation*}
    L=\{x\in\overline{E}:d_M(x,K_1\cup\Gamma_D)\leq2\}.
\end{equation*}
Since $M$ is complete and $K_1\cup\Gamma_D$ is compact, $L$ is compact.
By Proposition~\ref{prop:potential}, $G$ is continuous and strictly positive on $\overline{E}$. Hence $m=\min_L G>0$. We choose $s_0\in(0,\min\{m,1\})$, for every $p\in\{0<G<s_0\}$, the closed intrinsic ball $\overline{B}_M(p,1)$ is contained in $E\setminus K_1$ and is disjoint from $\Gamma_D$. In particular,
\begin{equation*}
    \Ric_M\geq-C_0g
    \qquad\text{on }\overline{B}_M(p,1).
\end{equation*}
Moreover, $G$ is positive and harmonic in $B_M(p,1)$ and satisfies the homogeneous Neumann boundary condition
along $B_M(p,1)\cap\partial M$. By continuity, it suffices to establish \eqref{eq:grad_bound} for $p\in\{0<G<s_0\}\setminus\partial M$.

Following the argument of Li and Yau \cite[Section~1]{LY86}, we set $f=\log G$, then
\begin{equation*}
    \Delta f=-|\nabla f|^2
    \quad\text{in }B_M(p,1),
    \qquad
    \partial_{\nu_{\partial M}}f=0
    \quad\text{on }B_M(p,1)\cap\partial M.
\end{equation*}
By the Bochner formula and the lower bound for $\Ric_M$, we obtain
\begin{equation*}
    \begin{aligned}
        \frac12\Delta|\nabla f|^2
        &=
        |\nabla^2 f|^2
        +\langle\nabla f,\nabla\Delta f\rangle
        +\Ric_M(\nabla f,\nabla f)\\
        &\geq
        \frac1n|\nabla f|^4
        -\langle\nabla f,\nabla|\nabla f|^2\rangle
        -C_0|\nabla f|^2.
    \end{aligned}
\end{equation*}

Let $r(x)=d_M(p,x)$ and consider the cutoff function $\phi(r)=(1-r^2)^2$ for $0\leq r\leq1$. A direct computation gives
\begin{equation*}
    \phi'(r)=-4r(1-r^2)\leq0,\qquad
    \frac{|\phi'(r)|^2}{\phi(r)}=16r^2\leq16,
    \qquad
    \phi''(r)\geq-4
\end{equation*}
for $0\leq r<1$. Let $x_0$ be a maximum point of
\begin{equation*}
    \Phi(x)=\phi(r(x))|\nabla f(x)|^2
\end{equation*}
on $\overline{B}_M(p,1)$. We may assume that $\Phi(x_0)>0$, so that $r(x_0)<1$.

We first show that $x_0\notin\partial M$. Suppose, to the contrary, that $x_0\in\partial M$. Since $\partial_{\nu_{\partial M}}f=0$, the vector field $\nabla f$ is tangent to $\partial M$ along the boundary. Differentiating the Neumann boundary condition along $\nabla f$ and using $h_{\partial M}=A_{\partial N}|_{T\partial M}\geq0$, we obtain
\begin{equation*}
    \begin{aligned}
        \frac12\partial_{\nu_{\partial M}}|\nabla f|^2
        &=
        \nabla^2f(\nabla f,\nu_{\partial M})=-h_{\partial M}(\nabla f,\nabla f)
        \leq0.
    \end{aligned}
\end{equation*}

Let $\gamma:[0,r(x_0)]\to M$ be a unit-speed minimizing geodesic joining $p$ to $x_0$. By the weak convexity of $\partial M$, $\gamma$ lies in the interior of $M$ except at its endpoint and meets $\partial M$ transversely at $x_0$.
We next estimate the Laplacian of the cutoff function at $x_0$. If $x_0=p$, then $\phi(r)$ is smooth near $p$ and
\begin{equation*}
    \nabla\phi(p)=0,
    \qquad
    \Delta\phi(p)=-4n.
\end{equation*}
If $x_0\neq p$, let $\gamma$ be a unit-speed minimizing geodesic joining $p$ to $x_0$. To deal with the possible lack of smoothness of $r$ at $x_0$, we set
\begin{equation*}
    r_\eps(x)=\eps+d_M(\gamma(\eps),x)
\end{equation*}
for sufficiently small $\eps>0$. Since $\gamma(\eps)$ is an interior point of the minimizing
geodesic from $x_0$ to $p$, the function $r_\eps$ is smooth near $x_0$. Moreover,
\begin{equation*}
    r_\eps(x)\geq r(x),
    \qquad
    r_\eps(x_0)=r(x_0).
\end{equation*}
Consequently, $\Phi_\eps=\phi(r_\eps)|\nabla f|^2$ attains a local maximum at $x_0$, with $\Phi_\eps(x_0)=\Phi(x_0)$.

By the Laplacian comparison theorem, we have 
\begin{equation*}
    \Delta r_\eps(x_0)
    \leq
    \frac{n-1}{r(x_0)-\eps}
    +(n-1)\sqrt{C_0}.
\end{equation*}
Taking $0<\eps<r(x_0)/2$, we obtain at $x_0$
\begin{equation*}
    \begin{aligned}
        \Delta\phi(r_\eps)
        &=
        \phi''(r_\eps)
        +\phi'(r_\eps)\Delta r_\eps\\
        &\geq
        -4-4(n-1)r(x_0)
        \left(\frac{1}{r(x_0)-\eps}+\sqrt{C_0}\right)\\
        &\geq
        -4-4(n-1)(2+\sqrt{C_0}).
    \end{aligned}
\end{equation*}
Thus, in either case, we may perform the following computations at $x_0$ with a smooth cutoff function, still denoted by $\phi$, satisfying
\begin{equation*}
    \frac{|\nabla\phi|^2}{\phi}\leq16,
    \qquad
    \Delta\phi\geq-C(n,C_0).
\end{equation*}

At the maximum point $x_0$, we have
\begin{equation*}
    \nabla(\phi|\nabla f|^2)=0,
    \qquad
    \Delta(\phi|\nabla f|^2)\leq0.
\end{equation*}
In particular,
\begin{equation*}
    \nabla|\nabla f|^2
    =-\frac{\nabla\phi}{\phi}|\nabla f|^2.
\end{equation*}
Combining this identity with the Bochner inequality, we obtain
\begin{equation*}
    \begin{aligned}
        0
        &\geq\Delta(\phi|\nabla f|^2)\\
        &=
        |\nabla f|^2\Delta\phi
        +2\langle\nabla\phi,\nabla|\nabla f|^2\rangle
        +\phi\Delta|\nabla f|^2\\
        &=
        \left(\Delta\phi
        -2\frac{|\nabla\phi|^2}{\phi}\right)|\nabla f|^2
        +\phi\Delta|\nabla f|^2\\
        &\geq
        \left(\Delta\phi
        -2\frac{|\nabla\phi|^2}{\phi}\right)|\nabla f|^2
        +\frac{2}{n}\phi|\nabla f|^4\\
        &\quad
        +2\langle\nabla f,\nabla\phi\rangle|\nabla f|^2
        -2C_0\phi|\nabla f|^2.
    \end{aligned}
\end{equation*}
Dividing by $|\nabla f|^2$ and using the preceding estimates for $\phi$, we deduce that
\begin{equation*}
    \begin{aligned}
        \frac{2}{n}\Phi(x_0)
        &\leq
        -\Delta\phi
        +2\frac{|\nabla\phi|^2}{\phi}
        +2|\nabla f||\nabla\phi|
        +2C_0\phi\\
        &\leq
        C(n,C_0)+32+8\Phi(x_0)^{1/2}+2C_0.
    \end{aligned}
\end{equation*}
By Young's inequality,
\begin{equation*}
    8\Phi(x_0)^{1/2}
    \leq\frac1n\Phi(x_0)+16n.
\end{equation*}
Consequently,
\begin{equation*}
    |\nabla\log G(p)|^2
    =\Phi(p)\leq\Phi(x_0)\leq C_1^2
\end{equation*}
for some constant $C_1=C_1(n,C_0)>0$. Since $p$ is arbitrary, the desired estimate follows by continuity up to $\Gamma_N$.
\end{proof}

As a consequence of the gradient estimate and the uniform local volume lower bound, we obtain the following compactness property of the level sets of $G$.

\begin{corollary}\label{cor:compact_level}
Under the hypotheses of Proposition~\ref{prop:grad}, the set
$
    \{x\in E:s_1\leq G(x)\leq s_2\}
$
is compact for every $0<s_1<s_2<s_0$.
\end{corollary}

\begin{proof}
Suppose, to the contrary, that $\{s_1\leq G\leq s_2\}$ is noncompact. Since this set is closed in $M$ and $M$ is complete, there exists a sequence $\{p_j\}$ diverging to infinity in $M$ such that
\begin{equation*}
    s_1\leq G(p_j)\leq s_2.
\end{equation*}
Choose $\rho>0$ sufficiently small such that
\begin{equation*}
    \rho<\min\{1,\rho_0\},
    \qquad
    C_1\rho<\log\frac{s_0}{s_2}.
\end{equation*}
By Proposition~\ref{prop:grad}, we have $B_M(p_j,\rho)\subset E$ for every $j$.

We claim that
\begin{equation*}
    B_M(p_j,\rho)\subset\{0<G<s_0\}.
\end{equation*}
Indeed, otherwise there exists a unit-speed minimizing geodesic starting at $p_j$ along which $G$ attains
the value $s_0$ for the first time at some distance less than $\rho$. Integrating \eqref{eq:grad_bound} along this geodesic up to the first such point gives
\begin{equation*}
    \log\frac{s_0}{s_2}
    \leq\log\frac{s_0}{G(p_j)}
    \leq C_1\rho,
\end{equation*}
which is a contradiction.

Hence, for every $x\in B_M(p_j,\rho)$, integrating \eqref{eq:grad_bound} along a minimizing geodesic joining $p_j$ to $x$ yields
\begin{equation*}
    G(x)\geq G(p_j)e^{-C_1\rho}
    \geq s_1e^{-C_1\rho}.
\end{equation*}
Passing to a subsequence, we may assume that the balls $B_M(p_j,\rho)$ are pairwise disjoint. By Lemma~\ref{lem:noncollapse}, we have
\begin{equation*}
    \operatorname{Vol}(B_M(p_j,\rho))\geq V_0\rho^n.
\end{equation*}
Consequently,
\begin{equation*}
    \begin{aligned}
        \int_E G^2\,dV
        &\geq
        \sum_{j=1}^{\infty}
        \int_{B_M(p_j,\rho)}G^2\,dV\\
        &\geq
        s_1^2e^{-2C_1\rho}
        \sum_{j=1}^{\infty}
        \operatorname{Vol}(B_M(p_j,\rho))\\
        &=\infty,
    \end{aligned}
\end{equation*}
contradicting $G\in L^2(E)$.
\end{proof}
\section{The Schoen-Yau inequality}\label{sec:coercivity}

Throughout this section, let $G$ be the harmonic function constructed in Section~\ref{sec:potential}. We shall prove that
\begin{equation}\label{eq:master_coerc}
  \gamma\int_E |\nabla G|^2\phi^2
  +c\int_E\phi^2\bigl|\nabla|\nabla G|\bigr|^2
  \leq \int_E |\nabla G|^2|\nabla\phi|^2
\end{equation}
for some $\gamma>0$ and $c\geq1/4$ independent of $\phi$. Here and below, $\phi$ is a compactly supported Lipschitz function on $E$ whose support lies in the stable region and is disjoint from the closed Dirichlet face $\overline{\Gamma_D}$. In particular, $\phi$ need not vanish on $\Gamma_N$.

The preceding lemma allows us to translate the ambient curvature assumptions into intrinsic Ricci curvature
bounds involving the potential of the Jacobi operator.

\begin{proposition}\label{prop:bochner_stab}
Let $\phi$ be a compactly supported Lipschitz function on $E$ as above, with support disjoint from $\overline{\Gamma_D}$. If $\Ric_M+\alpha\bigl(|A|^2 + \Ric_N(\eta,\eta)\bigr)g\geq0$ on $E$ for some $\alpha\in[0,1]$, then
\begin{equation}\label{eq:basic_D}
 \frac{1}{n-1}\int_E\phi^2\bigl|\nabla|\nabla G|\bigr|^2
 +(1-\alpha)\int_E\bigl|\nabla(\phi|\nabla G|)\bigr|^2
 \leq\int_E |\nabla G|^2|\nabla\phi|^2.
\end{equation}
\end{proposition}

\begin{proof}
Applying the stability inequality to $\varphi=\phi|\nabla G|$, we obtain
\begin{equation}\label{eq:stabilityG}
 \int_E \bigl(|A|^2 + \Ric_N(\eta,\eta)\bigr)\phi^2|\nabla G|^2
 +\int_{\Gamma_N} A_{\partial N}(\eta,\eta)\phi^2|\nabla G|^2
 \leq\int_E\bigl|\nabla(\phi|\nabla G|)\bigr|^2.
\end{equation}
On the one hand, we note that
\begin{equation}\label{eq:bdry_w2}
 \frac12\partial_{\nu_{\partial M}}|\nabla G|^2
 =\Hess G(\nabla G,\nu_{\partial M})
 =-A_{\partial N}(\nabla G,\nabla G)\leq0.
\end{equation}
On the other hand, integrating by parts gives
\begin{align*}
 \int_E\bigl|\nabla(\phi|\nabla G|)\bigr|^2
 &=\int_E |\nabla G|^2|\nabla\phi|^2+\phi^2\bigl|\nabla|\nabla G|\bigr|^2
   +\frac12\langle\nabla|\nabla G|^2,\nabla\phi^2\rangle\\
 &\leq\int_E |\nabla G|^2|\nabla\phi|^2+\phi^2\bigl|\nabla|\nabla G|\bigr|^2-\phi^2\bigl(|\Hess G|^2+\Ric_M(\nabla G,\nabla G)\bigr).
\end{align*}
At a point $p$ where $|\nabla G|>0$, choose an orthonormal frame with $e_1=\nabla G/|\nabla G|$. Since $\Delta G=0$, using the Cauchy--Schwarz inequality, we obtain 
\begin{align*}
 |\Hess G|^2
 &\geq \frac{n}{n-1}\Hess G(e_1,e_1)^2
       +2\sum_{i=2}^n\Hess G(e_1,e_i)^2\\
 &\geq \frac{n}{n-1}\bigl|\nabla|\nabla G|\bigr|^2.
\end{align*}
This inequality holds almost everywhere on $E$, since $\nabla|\nabla G|=0$ almost everywhere on $\{|\nabla G|=0\}$. Using this estimate and $\Ric_M\geq-\alpha\bigl(|A|^2 + \Ric_N(\eta,\eta)\bigr)g$ in the preceding inequality, we obtain
\begin{align*}
 \int_E\bigl|\nabla(\phi|\nabla G|)\bigr|^2
 +\frac{1}{n-1}\int_E\phi^2\bigl|\nabla|\nabla G|\bigr|^2
 &\leq \int_E |\nabla G|^2|\nabla\phi|^2+\alpha\int_E \bigl(|A|^2 + \Ric_N(\eta,\eta)\bigr)\phi^2|\nabla G|^2\\
 &\leq \int_E |\nabla G|^2|\nabla\phi|^2+\alpha\int_E\bigl|\nabla(\phi|\nabla G|)\bigr|^2,
\end{align*}
where the last step follows from \eqref{eq:stabilityG} and $A_{\partial N}(\eta,\eta)\geq0$. Rearrange them and complete the proof of \eqref{eq:basic_D}.
\end{proof}

To obtain the first term in \eqref{eq:master_coerc}, we apply the spectral gap from Section~\ref{sec:stab_gap} to $\phi|\nabla G|$. This gives
\begin{equation*}
 \delta_E\int_E |\nabla G|^2\phi^2
 \leq\int_E\bigl|\nabla(\phi|\nabla G|)\bigr|^2
 \leq 2\int_E\phi^2\bigl|\nabla|\nabla G|\bigr|^2+2\int_E |\nabla G|^2|\nabla\phi|^2.
\end{equation*}
In dimensions three and four, the coefficient $1/(n-1)$ in \eqref{eq:basic_D} already exceeds $1/4$.

\begin{proposition}\label{prop:coerc34}\label{prop:coerc5}
Suppose that one of the following conditions holds:
\begin{enumerate}
    \item[(i)] $n\in\{3,4\}$ and
    \begin{equation*}
        \Ric_M+\bigl(|A|^2+\Ric_N(\eta,\eta)\bigr)g\geq0
        \qquad\text{on }E.
    \end{equation*}

    \item[(ii)] $n=5$ and, for some fixed $\alpha\in(0,1)$,
    \begin{equation*}
        \Ric_M+\alpha\bigl(|A|^2+\Ric_N(\eta,\eta)\bigr)g
        \geq0
        \qquad\text{on }E.
    \end{equation*}
\end{enumerate}
Then the inequality \eqref{eq:master_coerc} holds with $\gamma>0$ and
$c\geq1/4$. More precisely, in case (i), we may take
\begin{equation*}
    c=\frac{\theta}{n-1},\qquad
    \gamma=\frac{(1-\theta)\delta_E}{2n},
    \qquad \frac{n-1}{4}<\theta<1,
\end{equation*}
while in case (ii), we may take
\begin{equation*}
    c=\frac14,\qquad
    \gamma=(1-\alpha)\delta_E.
\end{equation*}
\end{proposition}

\begin{proof}
In case (i), applying \eqref{eq:basic_D} with $\alpha=1$
and using the preceding spectral estimate, we obtain
\begin{equation*}
    \frac{\delta_E}{2n}
    \int_E|\nabla G|^2\phi^2
    \leq
    \int_E|\nabla G|^2|\nabla\phi|^2.
\end{equation*}
Multiplying this inequality by $1-\theta$ and adding
$\theta$ times \eqref{eq:basic_D} with $\alpha=1$, we obtain
\begin{equation*}
    \frac{(1-\theta)\delta_E}{2n}
    \int_E|\nabla G|^2\phi^2
    +\frac{\theta}{n-1}
    \int_E\phi^2\bigl|\nabla|\nabla G|\bigr|^2
    \leq
    \int_E|\nabla G|^2|\nabla\phi|^2.
\end{equation*}
Since $n\in\{3,4\}$, we may choose
$\theta\in((n-1)/4,1)$, so that $\gamma>0$ and $c>1/4$.

In case (ii), applying the exterior spectral gap to
$\phi|\nabla G|$ in \eqref{eq:basic_D} directly yields
\begin{equation}\label{eq:ca_est}
    (1-\alpha)\delta_E\int_E|\nabla G|^2\phi^2
    +\frac14\int_E\phi^2\bigl|\nabla|\nabla G|\bigr|^2
    \leq
    \int_E|\nabla G|^2|\nabla\phi|^2.
\end{equation}
Since $\alpha\in(0,1)$, we have $\gamma>0$ and $c=1/4$,
as desired.
\end{proof}

In particular, for a minimal hypersurface in $\R^6$,
the Gauss equation and $\tr A=0$ give
\begin{equation*}
    \Ric_M(X,X)
    =-|A(X,\cdot)|^2
    \geq-\frac45|A|^2
\end{equation*}
for every unit tangent vector $X$. Thus condition (ii)
is satisfied with $\alpha=4/5$, and we obtain
$c=1/4$ and $\gamma=\delta_\Omega/5$ when
$\delta_E=\delta_\Omega$.

\section{Compactness via a Hardy-Type Argument}\label{sec:hardy}\label{sec:proofs}

In this section, we combine the properties of the equilibrium potential established in Section~\ref{sec:potential} with the coercive integral estimates obtained in Section~\ref{sec:coercivity}. We will establish a Hardy-type nonexistence criterion for stable ends and complete the proof of main compactness theorems.

\subsection{A Hardy-type cancellation}

Let $E$ and $G$ satisfy Propositions~\ref{prop:potential} and \ref{prop:flux}, and let $s_0 \in (0, 1)$ and $C_1 < \infty$ be given by Proposition~\ref{prop:grad} so that $\{0 < G < s_0\}$ avoids $K_1$ and $\Gamma_D$ and satisfies
\begin{equation}\label{eq:sec5_grad}
  |\nabla G| \le C_1 G \qquad \text{on } \{0 < G < s_0\}.
\end{equation}
Assume further that fixed constants $\gamma > 0$ and $c \ge 1/4$ satisfy
\begin{equation}\label{eq:sec5_master}
  \gamma \int_E |\nabla G|^2 \phi^2 + c \int_E \phi^2 \bigl|\nabla|\nabla G|\bigr|^2 \le \int_E |\nabla G|^2 |\nabla \phi|^2
\end{equation}
for every compactly supported admissible Lipschitz $\phi$ with $\supp \phi \subset \{0 < G < s_0\}$.

By Corollary~\ref{cor:compact_level}, for every $\chi\in C_c^1((0,s_0))$, the function $\chi(G)$
has compact support in $\{0<G<s_0\}$. In particular, $\chi(G)$ is an admissible test function
in \eqref{eq:sec5_master}.

We now perform the critical Hardy cancellation directly on $E$.

\begin{proposition}\label{prop:hardy}
Under the assumptions \eqref{eq:sec5_grad}
and \eqref{eq:sec5_master}, let
$t=-\log(G/s_0)$ on $\{0<G<s_0\}$.
Then, for every $\psi\in C_c^\infty((0,\infty))$,
we have
\begin{equation}\label{eq:hardy_conclusion}
    \gamma\int_E G^{-1}|\nabla G|^2\psi^2\,dV
    \leq
    \int_E G^{-3}|\nabla G|^4\dot\psi^2\,dV
    +\frac12\int_E
    G^{-3}|\nabla G|^4\psi\dot\psi\,dV.
\end{equation}
\end{proposition}

\begin{proof}
Fix $\psi\in C_c^\infty((0,\infty))$ and set
$
    \varphi=G^{-1/2}\psi(t).
$
By Corollary~\ref{cor:compact_level}, $\varphi$ has
compact support in $\{0<G<s_0\}$ and is therefore
an admissible test function in
\eqref{eq:sec5_master}.
Here and below, functions involving $\psi(t)$ are
extended by zero outside $\{0<G<s_0\}$.

Since $\nabla t=-G^{-1}\nabla G$, we have
\begin{equation*}
    \nabla\varphi
    =
    -G^{-3/2}
    \left(\dot\psi+\frac12\psi\right)\nabla G.
\end{equation*}
Consequently,
\begin{equation*}
    |\nabla G|^2|\nabla\varphi|^2
    =
    G^{-3}|\nabla G|^4
    \left(
        \dot\psi^2+\psi\dot\psi+\frac14\psi^2
    \right).
\end{equation*}
Substituting $\varphi$ into \eqref{eq:sec5_master}
and using $c\geq1/4$, we obtain
\begin{equation}\label{eq:hardy_first}
    \begin{aligned}
        \gamma\int_E G^{-1}|\nabla G|^2\psi^2
        +\frac14\int_E
        G^{-1}|\nabla|\nabla G||^2\psi^2
        &\leq
        \int_E G^{-3}|\nabla G|^4\dot\psi^2
        +\int_E G^{-3}|\nabla G|^4\psi\dot\psi\\
        &\qquad\quad
        +\frac14\int_E G^{-3}|\nabla G|^4\psi^2.
    \end{aligned}
\end{equation}

To estimate the last term on the right-hand side,
we use the divergence theorem.
Since $\psi^2G^{-2}|\nabla G|^2\nabla G$ is compactly
supported away from $\Gamma_D$ and
$\partial_{\nu_{\partial M}}G=0$ on $\Gamma_N$,
we have
\begin{equation*}
    \int_E
    \operatorname{div}_M
    \left(\psi^2G^{-2}|\nabla G|^2\nabla G\right)
    \,dV=0.
\end{equation*}
Using $\Delta G=0$ and $\nabla t=-G^{-1}\nabla G$,
we deduce that
\begin{equation*}
    \begin{aligned}
        2\int_E G^{-3}|\nabla G|^4\psi^2
        &=
        \int_E G^{-2}\psi^2
        \langle\nabla|\nabla G|^2,\nabla G\rangle
        -2\int_E G^{-3}|\nabla G|^4\psi\dot\psi.
    \end{aligned}
\end{equation*}
By the Cauchy--Schwarz and Young inequalities,
\begin{equation*}
    \begin{aligned}
        G^{-2}\psi^2
        \langle\nabla|\nabla G|^2,\nabla G\rangle
        &\leq
        2G^{-2}|\nabla G|^2
        |\nabla|\nabla G||\psi^2\\
        &\leq
        G^{-3}|\nabla G|^4\psi^2
        +G^{-1}|\nabla|\nabla G||^2\psi^2
    \end{aligned}
\end{equation*}
almost everywhere in $E$.
It follows that
\begin{equation}\label{eq:hardy_second}
    \begin{aligned}
        \frac14\int_E G^{-3}|\nabla G|^4\psi^2
        &\leq
        \frac14\int_E
        G^{-1}|\nabla|\nabla G||^2\psi^2
        -\frac12\int_E
        G^{-3}|\nabla G|^4\psi\dot\psi.
    \end{aligned}
\end{equation}
Substituting \eqref{eq:hardy_second} into
\eqref{eq:hardy_first} yields
\eqref{eq:hardy_conclusion}.
\end{proof}

\subsection{A nonexistence criterion for stable ends}

Combining Proposition~\ref{prop:hardy} with the logarithmic gradient estimate and the conservation of flux, we obtain the following nonexistence criterion.

\begin{theorem}\label{thm:obstruction}
There is no stable end $E$ admitting an equilibrium potential $G$ as in Propositions~\ref{prop:potential} and \ref{prop:flux} with compact level bands as in Corollary~\ref{cor:compact_level} that satisfies \eqref{eq:sec5_grad} and \eqref{eq:sec5_master} with $\gamma > 0$ and $c \ge 1/4$.
\end{theorem}

\begin{proof}
By \eqref{eq:sec5_grad}, $G^{-3} |\nabla G|^4 \le C_1^2 G^{-1} |\nabla G|^2$ on $\{0 < G < s_0\}$. Inserting this bound into \eqref{eq:hardy_conclusion} gives
\begin{equation}\label{eq:almost_done}
  \gamma \int_E G^{-1} |\nabla G|^2 \psi(t)^2 \, dV \le C_1^2 \int_E G^{-1} |\nabla G|^2 \left(\dot{\psi}(t)^2 + \frac{1}{2}|\psi(t)\dot{\psi}(t)|\right) dV
\end{equation}
for every $\psi \in C^\infty_c((0, \infty))$. For any bounded measurable function $h$ compactly supported in $(0, \infty)$, the coarea formula and exact flux conservation \eqref{eq:exact_flux} give
\[
  \begin{multlined}
    \int_E G^{-1} |\nabla G|^2 h\big(-\log(G/s_0)\big) \, dV \\
    = \int_0^{s_0} s^{-1} h\big(-\log(s/s_0)\big) \left(\int_{\{G=s\}} |\nabla G|\,d\sigma\right) ds = \Capop(E) \int_0^\infty h(t) \, dt.
  \end{multlined}
\]
Dividing \eqref{eq:almost_done} by $\Capop(E) > 0$, we obtain, for every $\psi \in C^\infty_c((0, \infty))$,
\[
  \begin{multlined}
    \gamma \int_0^\infty \psi(t)^2 \, dt \le C_1^2 \int_0^\infty \left(\dot{\psi}(t)^2 + \frac{1}{2}|\psi(t)\dot{\psi}(t)|\right) dt. \\
  \end{multlined}
\]
For any $L > 1$, choose $\psi_L \in C^\infty_c((0, \infty))$ with $0 \le \psi_L \le 1$, $\psi_L \equiv 1$ on $[2, L + 2]$, $\supp \psi_L \subset [1, L + 3]$, and $|\dot{\psi}_L| \le 2$ on the two unit-length transition intervals $[1, 2]$ and $[L + 2, L + 3]$. Then $\gamma L \le C_1^2 \cdot 2(4 + 1) = 10 C_1^2$. Letting $L \to \infty$ gives a contradiction.
\end{proof}

\subsection{Compactness in uniformly convex Euclidean domains}

We now apply Theorem~\ref{thm:obstruction} to establish compactness for finite index free boundary minimal hypersurfaces in bounded uniformly convex Euclidean domains, where $3\leq n\leq 5$.

\begin{proof}[Proof of Theorem~\ref{thm:eucl}]
Assume that $M$ is a complete, two-sided, noncompact finite index free boundary minimal hypersurface in $\Omega^{n+1}\subset\mathbb{R}^{n+1}$. Hence, there exists a compact set $K \Subset M$ outside which $M$ is stable, and we choose an unbounded connected component $E_0 \subset M \setminus K$, which has infinite volume. By Proposition~\ref{prop:bdry_gap}, we conclude that there exists a spectral gap $\delta_\Omega > 0$ on $E_{0}$. According to Propositions~\ref{prop:potential} and \ref{prop:flux}, we can construct the equilibrium potential $G$ on a smaller end $E \subset E_0$ with $\Capop(E) > 0$. Since $n \in \{3, 4, 5\}$, Propositions~\ref{prop:curv} and \ref{prop:grad} yield $|\nabla G| \le C_1 G$ on $\{0 < G < s_0\}$.

For $n \in \{3, 4\}$, Lemma~\ref{lem:gauss}(b) gives $\Ric_M + |A|^2 g \ge 0$, so Proposition~\ref{prop:coerc34} supplies \eqref{eq:sec5_master} with $\gamma > 0$ and $c > 1/4$. For $n = 5$, Proposition~\ref{prop:coerc5} (with $\alpha = 4/5$ and $\delta_E = \delta_\Omega$) supplies \eqref{eq:sec5_master} with $\gamma = \frac{\delta_\Omega}{5} > 0$ and $c = \frac14$. In all three dimensions, Theorem~\ref{thm:obstruction} gives a contradiction.
\end{proof}

Another consequence of Theorem~\ref{thm:eucl} is the following instability result.
\begin{corollary}\label{cor:instab}
Let $F : (M^n, \partial M) \to ({\Omega}^{n+1}, \partial \Omega)$ be a complete two-sided free boundary minimal hypersurface with $n=3,4,5$. If $\Omega$ is a uniformly convex boundary in $\mathbb{R}^{n+1}$ and $M$ is noncompact, then for every compact $K \Subset M$, there exists $f \in C^\infty_c(M \setminus K)$ with $Q(f, f) < 0$. Consequently, $\ind(M) = \infty$.
\end{corollary}

\subsection{Compactness in Riemannian manifolds}

We next prove the compactness of the finite index free boundary CMC hypersurfaces in Riemannian manifolds with weakly convex boundary. In this setting, the spectral gap follows from the lower bound on the normal Ricci curvature together with the constant mean curvature.

\begin{proof}[Proof of Theorem~\ref{thm:cmc34}]
Assume $M$ is noncompact and choose a strongly stable exterior component $E_0 \subset M \setminus K$. Lemma~\ref{lem:noncollapse} gives infinite volume on every unbounded component, and the stability inequality gives the spectral gap $\delta_0 > 0$. Propositions~\ref{prop:potential}, \ref{prop:flux}, \ref{prop:curv}, and \ref{prop:grad} supply $G$ on $E \subset E_0$ with $\Capop(E) > 0$ and $|\nabla G| \le C_1 G$ on $\{0 < G < s_0\}$. By Lemma~\ref{lem:gauss}(b), \eqref{eq:biric_hyp} yields $\Ric_M + \bigl(|A|^2 + \Ric_N(\eta,\eta)\bigr)g \ge 0$. Since $n \in \{3, 4\}$, Proposition~\ref{prop:coerc34} yields \eqref{eq:sec5_master} with $\gamma > 0$ and $c > 1/4$, contradicting Theorem~\ref{thm:obstruction}.
\end{proof}

\begin{proof}[Proof of Theorem~\ref{thm:cmc5}]
Suppose that $M$ is noncompact. Enlarge $K$ so that strong stability and \eqref{eq:strict_spec} hold on $M\setminus K$. Since $|A|^2+\Ric_N(\eta,\eta)\geq H^2/5+\Ric_N(\eta,\eta)\geq\delta_0$, stability and weak convexity give the exterior spectral gap with $\delta_E=\delta_0$. As in the preceding proof, we obtain $E$ and $G$ satisfying \eqref{eq:sec5_grad} and the conclusion of Corollary~\ref{cor:compact_level}. By Lemma~\ref{lem:gauss}(c) and \eqref{eq:strict_spec},
\begin{equation*}
    \Ric_M+\alpha\bigl(|A|^2+\Ric_N(\eta,\eta)\bigr)g\geq0
    \qquad\text{on }E.
\end{equation*}
Proposition~\ref{prop:coerc5} now gives \eqref{eq:sec5_master} with $\gamma=(1-\alpha)\delta_0>0$ and $c=1/4$, contradicting Theorem~\ref{thm:obstruction}.
\end{proof}

Specializing the preceding arguments to Euclidean domains, we obtain the following corollary for free boundary hypersurfaces with nonzero constant mean curvature.

\begin{corollary}\label{cor:eucl_cmc}
Let $n \in \{3, 4, 5\}$ and let $N \subset \R^{n+1}$ be a smooth weakly convex domain of bounded geometry. Let $F : (M^n, \partial M) \to (N, \partial N)$ be a connected, complete, two-sided finite-index free boundary CMC immersion with $H \neq 0$. When $n = 5$, assume in addition that for some fixed $\alpha \in (0, 1)$, the principal curvatures $\lambda_1, \dots, \lambda_5$ satisfy
\begin{equation}\label{eq:pinch5}
  H \lambda_i - \lambda_i^2 + \alpha \sum_{j=1}^5 \lambda_j^2 \ge 0, \qquad i = 1, \dots, 5,
\end{equation}
outside a compact set. Then $M$ is compact.
\end{corollary}

\begin{proof}[Proof of Corollary~\ref{cor:eucl_cmc}]
For $n \in \{3, 4\}$, $\Ric_N = \biRic_N = 0$ and $H^2/n > 0$, so Theorem~\ref{thm:cmc34} applies directly. For $n = 5$, diagonalizing $A$ in a principal frame gives $\Ric_M(e_i, e_i) + \alpha \bigl(|A|^2 + \Ric_N(\eta,\eta)\bigr) = H\lambda_i - \lambda_i^2 + \alpha\sum_{j=1}^5 \lambda_j^2$, so \eqref{eq:pinch5} gives $\Ric_M+\alpha|A|^2g\geq0$ outside a compact set. If $M$ were noncompact, strong stability there (after enlarging the compact set), weak convexity and $|A|^2\geq H^2/5$ would give $\delta_E=H^2/5>0$. Constructing $E$ and $G$ as above, Proposition~\ref{prop:coerc5} gives \eqref{eq:sec5_master} with $\gamma=(1-\alpha)H^2/5>0$ and $c=1/4$, again contradicting Theorem~\ref{thm:obstruction}.
\end{proof}

\section{Compactness and Nonexistence of FBMH in $\B^{7}$}\label{sec:ball7}

For complete two-sided finite index free boundary minimal hypersurfaces in $\B^{7}$, the coefficient $1/(n-1)=1/5$ arising from the refined Kato inequality is smaller than the coefficient $1/4$ required in Section~\ref{sec:hardy}. In order to overcome this difficulty, we use the Simons identity and the contracted Bianchi identity, together with the boundary identities for the second fundamental form (cf. \cite{Hong-Li-Wang}).

We aim to prove the following compactness result in this section.
\begin{theorem}\label{thm:ball7_compact}
Let $F:(M^6,\partial M)\to({\B^7},\Sp^6)$ be a connected, complete, two-sided free boundary finite index minimal hypersurface. Then $M$ is compact.
\end{theorem}

\begin{corollary}\label{thm:ball7_stable}
There is no complete two-sided stable free boundary minimal hypersurface in $\B^7$.
\end{corollary}

\begin{proof}[Proof of Theorem~\ref{thm:ball7_compact}]
Suppose, to the contrary, that $M$ is noncompact.
Since $M$ has finite Morse index, it is strongly stable outside a compact subset.
As in Section~\ref{sec:potential}, choose an unbounded connected domain $E$
in this stable region with compact inner boundary $\Gamma_D$ meeting
$\partial M$ orthogonally whenever they intersect.
By Lemma~\ref{lem:noncollapse} and Proposition~\ref{prop:bdry_gap},
$E$ has infinite volume and satisfies
\begin{equation*}
    \delta_E\int_E f^2\leq\int_E|\nabla f|^2
    \qquad\text{for all }f\in\T(E)
\end{equation*}
for some $\delta_E>0$.
By Propositions~\ref{prop:potential} and~\ref{prop:flux},
the equilibrium potential $G\in H^1(E)$ satisfies
\eqref{eq:potential} and the flux identity \eqref{eq:exact_flux},
with $\Capop(E)>0$.
Propositions~\ref{prop:curv} and~\ref{prop:grad} give
$s_0\in(0,1)$ and constants $C_0,C_1>0$ such that
\begin{equation}\label{eq:b7-G}
    |A|\leq C_0,\qquad |\nabla G|\leq C_1G
    \quad\text{on }\{0<G<s_0\}.
\end{equation}
Since the second fundamental form of the unit sphere with respect to its
outward normal is the induced metric, stability on $E$ gives
\begin{equation}\label{eq:b7-stab}
    \int_E |A|^2f^2+\int_{\Gamma_N}f^2
    \leq\int_E|\nabla f|^2,
    \qquad f\in\T(E).
\end{equation}

We first record two boundary identities. Write $\nu=\nu_{\partial M}$.
Along $\partial M$, the free boundary condition gives $F=\nu$.
Thus $\overline{\nabla}_X\nu=X$ for every $X\in T\partial M$.
Taking the tangential and normal components along $M$, we obtain
$\nabla_X\nu=X$ and $A(X,\nu)=0$.
Differentiating $\langle\nabla G,\nu\rangle=0$ along $\nabla G$ gives
\begin{equation}\label{eq:b7-bound-w}
    \frac12\partial_\nu|\nabla G|^2=-|\nabla G|^2
    \quad\text{on }\Gamma_N\cap\{0<G<s_0\}.
\end{equation}
Let $e_1,\ldots,e_5$ be a local orthonormal frame tangent to $\partial M$ and set $e_6=\nu$. Differentiating $A(e_b,\nu)=0$ along $e_a$ and using the Codazzi equation, we obtain
\begin{equation*}
    (\nabla_\nu A)_{ab}=(\nabla_{e_a}A)_{b6}
    =A_{66}\delta_{ab}-A_{ab},\qquad 1\leq a,b\leq5.
\end{equation*}
Since $\tr A=0$, it follows that $(\nabla_\nu A)_{66}=-6A_{66}$. Consequently,
\begin{align*}
    \frac12\partial_\nu|A|^2
    &=\sum_{a,b=1}^5 A_{ab}(A_{66}\delta_{ab}-A_{ab})-6A_{66}^2\\
    &=-|A|^2-6A_{66}^2,
\end{align*}
which gives
\begin{equation}\label{eq:b7-bound-q}
    \partial_\nu|A|^2=-2|A|^2-12A(\nu,\nu)^2\leq0
    \quad\text{on }\Gamma_N.
\end{equation}

For $L>3$, choose $\psi_L\in C_c^\infty((0,\infty))$ such that $0\leq\psi_L\leq1$, $\psi_L=1$ on $[2,L]$, and $\supp\psi_L\subset[1,L+1]$. We choose $\psi_L$ so that its first and second derivatives are bounded independently of $L$. As in Section~\ref{sec:hardy}, let $t=-\log(G/s_0)$ on $\{0<G<s_0\}$ and, for simplicity, write $\psi=\psi_L(t)$, with a dot denoting differentiation with respect to $t$. All functions involving $\psi$ are extended by zero outside $\{0<G<s_0\}$.

For each fixed $L$, we have
\begin{equation*}
    \supp\psi\subset
    \{s_0e^{-(L+1)}\leq G\leq s_0e^{-1}\}.
\end{equation*}
By Corollary~\ref{cor:compact_level}, this set is compact and disjoint
from $\Gamma_D$. Thus the test functions and vector fields below
involving $\psi$ or its derivatives have compact support away from
$\Gamma_D$. Since $|\nabla G|$ and $|A|$ are locally Lipschitz there,
the corresponding test functions belong to $\T(E)$.
Only $\Gamma_N$ contributes boundary terms in the integrations by parts.
On the support of the cutoff, the Neumann condition gives
$\partial_\nu G=0$ and hence the normal derivative of every smooth
function of $G$ vanishes.

By the Gauss equation, $\Ric_M=-A^2$. The Bochner formula for $G$
and Simons' identity for $A$ therefore give
\begin{equation}\label{eq:b7-bochner-simons}
\begin{aligned}
    \frac12\Delta|\nabla G|^2&=|\nabla^2G|^2-|A\nabla G|^2,\\
    \frac12\Delta|A|^2&=|\nabla A|^2-|A|^4.
\end{aligned}
\end{equation}

By \eqref{eq:exact_flux}, the coarea formula and the change of variables
$t=-\log(G/s_0)$, for every $k\in L^1((0,\infty))$ we have
\begin{equation}\label{eq:b7-logflux}
    \int_E G^{-1}|\nabla G|^2k(t)
    =\Capop(E)\int_0^\infty k(t)\,dt,
\end{equation}
where $k(t)$ is extended by zero outside $\{0<G<s_0\}$. In what follows, $O(1)$ denotes a quantity bounded in absolute value
independently of $L$. Since $\dot\psi_L$ and $\ddot\psi_L$ are uniformly
bounded and supported in $[1,2]\cup[L,L+1]$, \eqref{eq:b7-logflux} gives
\begin{equation*}
    \int_E G^{-1}|\nabla G|^2
    \bigl(|\dot\psi|+\dot\psi^2+|\ddot\psi|\bigr)=O(1).
\end{equation*}
By \eqref{eq:b7-G}, the same bound holds with $G^{-1}|\nabla G|^2$
replaced by $G^{-3}|\nabla G|^4$ or $G^{-1}|A|^2|\nabla G|^2$.

It follows from \eqref{eq:b7-logflux} that
\begin{equation*}
    \int_E G^{-1}|\nabla G|^2\psi^2=\Capop(E)L+O(1).
\end{equation*}
Applying the spectral gap inequality to $\sqrt G\psi$, we obtain
\begin{align*}
    \delta_E\int_E G\psi^2
    &\leq\int_E G^{-1}|\nabla G|^2
       \left(\frac12\psi-\dot\psi\right)^2=\frac14\int_E G^{-1}|\nabla G|^2\psi^2+O(1).
\end{align*}
On the other hand, the Cauchy--Schwarz inequality gives
\begin{equation*}
    \left(\int_E G^{-1}|\nabla G|^2\psi^2\right)^2
    \leq\left(\int_E G^{-3}|\nabla G|^4\psi^2\right)
       \left(\int_E G\psi^2\right).
\end{equation*}
Since $\Capop(E)>0$, the preceding inequalities imply that
\begin{equation}\label{eq:b7-divergence}
    \int_E G^{-3}|\nabla G|^4\psi^2\longrightarrow\infty
    \qquad\text{as }L\to\infty.
\end{equation}

We next estimate the curvature terms. Note that the vector field $G^{-2}|\nabla G|^2\psi^2\nabla G$
has zero normal component along $\Gamma_N$.
Integrating its divergence and using $\nabla t=-G^{-1}\nabla G$, we obtain
\begin{align}\label{eq:b7-mixed}
    \int_E G^{-2}|\nabla G|\psi^2
        \langle\nabla|\nabla G|,\nabla G\rangle
    &=\int_E G^{-3}|\nabla G|^4\psi^2
        +\int_E G^{-3}|\nabla G|^4\psi\dot\psi\notag\\
    &=\int_E G^{-3}|\nabla G|^4\psi^2+O(1).
\end{align}
By the Cauchy--Schwarz inequality, we have
\begin{equation}\label{eq:b7-X-lower}
    \int_E G^{-1}\psi^2\bigl|\nabla|\nabla G|\bigr|^2
    \geq\int_E G^{-3}|\nabla G|^4\psi^2-O(1).
\end{equation}

In \eqref{eq:b7-stab}, take $f=G^{-1/2}|\nabla G|\psi$ and discard
the nonnegative boundary integral. Integrating the mixed term by parts and using $\partial_\nu(G^{-1}\psi^2)=0$ along $\Gamma_N$, we obtain
\begin{align*}
    \int_E G^{-1}|A|^2|\nabla G|^2\psi^2
    &\leq\int_E G^{-1}\psi^2\bigl|\nabla|\nabla G|\bigr|^2+\int_E|\nabla G|^2\bigl|\nabla(G^{-1/2}\psi)\bigr|^2\\
    &\quad-\frac12\int_E|\nabla G|^2\Delta(G^{-1}\psi^2).
\end{align*}
Using $\Delta G=0$, we compute
\begin{align*}
    \bigl|\nabla(G^{-1/2}\psi)\bigr|^2
    &=G^{-3}|\nabla G|^2\left(\frac12\psi+\dot\psi\right)^2,\\
    \Delta(G^{-1}\psi^2)
    &=G^{-3}|\nabla G|^2
       (2\psi^2+6\psi\dot\psi+2\dot\psi^2+2\psi\ddot\psi).
\end{align*}
Hence
\begin{equation}\label{eq:b7-Q}
\begin{aligned}
    \int_E G^{-1}|A|^2|\nabla G|^2\psi^2
    &\leq\int_E G^{-1}\psi^2\bigl|\nabla|\nabla G|\bigr|^2-\frac34\int_E G^{-3}|\nabla G|^4\psi^2+O(1).
\end{aligned}
\end{equation}

Multiplying the first identity in \eqref{eq:b7-bochner-simons}
by $G^{-1}\psi^2$ and integrating by parts twice, we obtain
\begin{align*}
    \int_E G^{-1}|\nabla^2G|^2\psi^2
    &=\int_E G^{-1}|A\nabla G|^2\psi^2
      +\frac12\int_E|\nabla G|^2\Delta(G^{-1}\psi^2)-\int_{\Gamma_N}G^{-1}|\nabla G|^2\psi^2,
\end{align*}
where we used \eqref{eq:b7-bound-w} and the Neumann condition.
Dropping the nonpositive boundary term and using the expression for
$\Delta(G^{-1}\psi^2)$ above gives
\begin{equation}\label{eq:b7-Z}
    \int_E G^{-1}|\nabla^2G|^2\psi^2
    \leq\int_E G^{-1}|A\nabla G|^2\psi^2
       +\int_E G^{-3}|\nabla G|^4\psi^2+O(1).
\end{equation}
Since $n=6$, the refined Kato inequality for harmonic functions gives
\begin{equation*}
    |\nabla^2G|^2\geq\frac65\bigl|\nabla|\nabla G|\bigr|^2.
\end{equation*}
Moreover, since $\tr A=0$, we have $|AX|^2\leq\frac56|A|^2|X|^2$ for every $X\in TM$. Combining these inequalities with \eqref{eq:b7-Q} and \eqref{eq:b7-Z}, we obtain
\begin{align*}
    \frac65\int_E G^{-1}\psi^2\bigl|\nabla|\nabla G|\bigr|^2
    &\leq\int_E G^{-1}|A\nabla G|^2\psi^2
       +\int_E G^{-3}|\nabla G|^4\psi^2+O(1)\\
    &\leq\frac56\int_E G^{-1}|A|^2|\nabla G|^2\psi^2
       +\int_E G^{-3}|\nabla G|^4\psi^2+O(1)\\
    &\leq\frac56\int_E G^{-1}\psi^2\bigl|\nabla|\nabla G|\bigr|^2+\frac38\int_E G^{-3}|\nabla G|^4\psi^2+O(1).
\end{align*}
Therefore,
\begin{equation*}
    \int_E G^{-1}\psi^2\bigl|\nabla|\nabla G|\bigr|^2
    \leq\frac{45}{44}\int_E G^{-3}|\nabla G|^4\psi^2+O(1).
\end{equation*}
Substituting this into \eqref{eq:b7-Q} yields
\begin{equation}\label{eq:b7-Q-upper}
    \int_E G^{-1}|A|^2|\nabla G|^2\psi^2
    \leq\frac3{11}\int_E G^{-3}|\nabla G|^4\psi^2+O(1).
\end{equation}
Similarly, by the refined Kato inequality, \eqref{eq:b7-Z} and \eqref{eq:b7-X-lower}, we have
\begin{equation}\label{eq:b7-R-lower}
    \int_E G^{-1}|A\nabla G|^2\psi^2
    \geq\frac15\int_E G^{-3}|\nabla G|^4\psi^2-O(1).
\end{equation}

We now estimate $\int_E G|A|^4\psi^2$ using the Simons identity. For a compactly supported admissible Lipschitz function $\xi$ with $\supp\xi\subset\{0<G<s_0\}$, multiplying the second identity in \eqref{eq:b7-bochner-simons} by $\xi^2$ and using \eqref{eq:b7-bound-q}, we obtain
\begin{equation*}
    \int_E\xi^2|\nabla A|^2
    \leq\int_E|A|^4\xi^2
       -2\int_E|A|\xi\langle\nabla|A|,\nabla\xi\rangle.
\end{equation*}
On the other hand, applying \eqref{eq:b7-stab} to $|A|\xi$ gives
\begin{align*}
    \int_E|A|^4\xi^2
    &\leq\int_E\xi^2\bigl|\nabla|A|\bigr|^2
       +\int_E|A|^2|\nabla\xi|^2+2\int_E|A|\xi\langle\nabla|A|,\nabla\xi\rangle.
\end{align*}
Combining the preceding inequalities with $|\nabla A|^2\geq\frac43\bigl|\nabla|A|\bigr|^2$, we obtain
\begin{equation}\label{eq:b7-SSY}
    \frac13\int_E\xi^2\bigl|\nabla|A|\bigr|^2
    \leq\int_E|A|^2|\nabla\xi|^2.
\end{equation}
Taking $\xi=\sqrt G\psi$ in \eqref{eq:b7-SSY} and using
\eqref{eq:b7-G} and \eqref{eq:b7-logflux}, we obtain
\begin{align*}
    \frac13\int_E G\psi^2\bigl|\nabla|A|\bigr|^2
    &\leq\int_E G^{-1}|A|^2|\nabla G|^2
       \left(\frac12\psi-\dot\psi\right)^2\\
    &=\frac14\int_E G^{-1}|A|^2|\nabla G|^2\psi^2+O(1).
\end{align*}
Applying \eqref{eq:b7-stab} to $|A|\sqrt G\psi$ and integrating
the mixed term by parts, using $\partial_\nu(G\psi^2)=0$ along
$\Gamma_N$, we obtain
\begin{align*}
    \int_E G|A|^4\psi^2
    &\leq\int_E G\psi^2\bigl|\nabla|A|\bigr|^2
       +\int_E|A|^2\bigl|\nabla(\sqrt G\psi)\bigr|^2-\frac12\int_E|A|^2\Delta(G\psi^2).
\end{align*}
Since
\begin{equation*}
    \Delta(G\psi^2)=2G^{-1}|\nabla G|^2
       (\dot\psi^2+\psi\ddot\psi-\psi\dot\psi),
\end{equation*}
the last term is $O(1)$. Combining this with the preceding estimate and \eqref{eq:b7-Q-upper}, we obtain
\begin{equation}\label{eq:b7-P}
\begin{aligned}
    \int_E G|A|^4\psi^2
    &\leq\int_E G^{-1}|A|^2|\nabla G|^2\psi^2+O(1)\leq\frac3{11}\int_E G^{-3}|\nabla G|^4\psi^2+O(1).
\end{aligned}
\end{equation}

To estimate the pairing of $A^2$ with $\nabla^2G$, we compare the
trace-free Hessian of $G$ with
$(6\,dG\otimes dG-|\nabla G|^2g)/(5G)$.
This choice allows us to evaluate the mixed term in the squared
difference by \eqref{eq:b7-mixed}. Indeed, since $\Delta G=0$ and
$\dim M=6$, we have
\begin{align*}
    \left|\frac{6\,dG\otimes dG-|\nabla G|^2g}{5G}\right|^2
    &=\frac65 G^{-2}|\nabla G|^4,\\
    \left\langle\nabla^2G,
      \frac{6\,dG\otimes dG-|\nabla G|^2g}{5G}\right\rangle
    &=\frac65G^{-1}|\nabla G|
       \langle\nabla|\nabla G|,\nabla G\rangle.
\end{align*}
Expanding the square and using \eqref{eq:b7-mixed}, we obtain
\begin{align*}
    &\int_E G^{-1}\psi^2
       \left|\nabla^2G-\frac{6\,dG\otimes dG-|\nabla G|^2g}{5G}\right|^2\\
    &\qquad=\int_E G^{-1}|\nabla^2G|^2\psi^2
       -\frac65\int_E G^{-3}|\nabla G|^4\psi^2+O(1).
\end{align*}
It follows from \eqref{eq:b7-Z}, the inequality $|A\nabla G|^2\leq\frac56|A|^2|\nabla G|^2$ and \eqref{eq:b7-Q-upper} that
\begin{align}\label{eq:b7-Y}
    &\int_E G^{-1}\psi^2
       \left|\nabla^2G-\frac{6\,dG\otimes dG-|\nabla G|^2g}{5G}\right|^2\notag\\
    &\qquad\leq\int_E G^{-1}|A\nabla G|^2\psi^2
       -\frac15\int_E G^{-3}|\nabla G|^4\psi^2+O(1)\notag\\
    &\qquad\leq\frac3{110}\int_E G^{-3}|\nabla G|^4\psi^2+O(1).
\end{align}

We now show that $\int_E\psi^2\langle A^2,\nabla^2G\rangle$
is bounded independently of $L$, whereas the preceding estimates
force it to diverge as $L\to\infty$.
By the Gauss equation and the contracted Bianchi identity,
\begin{equation*}
    \frac12|A|^2g-A^2=\Ric_M-\frac12R_Mg,
    \qquad
    \divg_M\left(\frac12|A|^2g-A^2\right)=0,
\end{equation*}
where $R_M$ denotes the scalar curvature of $M$. Along $\Gamma_N$ on the support of $\psi$, the identities $A(\nu,X)=0$ for every $X\in T\partial M$ and $\partial_\nu G=0$ imply that
\begin{equation*}
    \left\langle\left(\frac12|A|^2g-A^2\right)\nabla G,\nu\right\rangle=0.
\end{equation*}
Consequently, integrating the divergence of $\psi^2(\frac12|A|^2g-A^2)\nabla G$ and using $\Delta G=0$, we obtain
\begin{align*}
    \int_E\psi^2\langle A^2,\nabla^2G\rangle
    &=-2\int_E G^{-1}\psi\dot\psi
       \left(\frac12|A|^2|\nabla G|^2-|A\nabla G|^2\right).
\end{align*}
By \eqref{eq:b7-G} and \eqref{eq:b7-logflux}, the right-hand side is bounded in absolute value independently of $L$. Thus
\begin{equation}\label{eq:b7-I-upper}
    \left|\int_E\psi^2\langle A^2,\nabla^2G\rangle\right|=O(1).
\end{equation}
On the other hand, by \eqref{eq:b7-Q-upper} and \eqref{eq:b7-R-lower},
\begin{align}\label{eq:b7-I-main}
    \int_E\psi^2\left\langle A^2,
       \frac{6\,dG\otimes dG-|\nabla G|^2g}{5G}\right\rangle
    &=\frac65\int_E G^{-1}|A\nabla G|^2\psi^2
       -\frac15\int_E G^{-1}|A|^2|\nabla G|^2\psi^2\notag\\
    &\geq\left(\frac6{25}-\frac3{55}\right)
       \int_E G^{-3}|\nabla G|^4\psi^2-O(1)\notag\\
    &=\frac{51}{275}\int_E G^{-3}|\nabla G|^4\psi^2-O(1).
\end{align}
Moreover, since $|A^2|^2\leq|A|^4$, the Cauchy--Schwarz inequality, \eqref{eq:b7-P} and \eqref{eq:b7-Y} give
\begin{align*}
    &\left|\int_E\psi^2\left\langle A^2,
       \nabla^2G-\frac{6\,dG\otimes dG-|\nabla G|^2g}{5G}\right\rangle\right|\\
    &\qquad\leq\left(\int_E G|A|^4\psi^2\right)^{1/2}\left(\int_E G^{-1}\psi^2
       \left|\nabla^2G-\frac{6\,dG\otimes dG-|\nabla G|^2g}{5G}\right|^2\right)^{1/2}\\
    &\qquad\leq\frac3{11\sqrt{10}}\int_E G^{-3}|\nabla G|^4\psi^2+O(1).
\end{align*}
Combining this with \eqref{eq:b7-I-main}, we obtain
\begin{equation}\label{eq:b7-contradiction}
\begin{aligned}
    \int_E\psi^2\langle A^2,\nabla^2G\rangle
    &\geq\left(\frac{51}{275}-\frac3{11\sqrt{10}}\right)
       \int_E G^{-3}|\nabla G|^4\psi^2-O(1).
\end{aligned}
\end{equation}
Since $\frac{51}{275}-\frac3{11\sqrt{10}}>0$,
\eqref{eq:b7-divergence} and \eqref{eq:b7-contradiction} imply that
\begin{equation*}
    \int_E\psi^2\langle A^2,\nabla^2G\rangle\longrightarrow+\infty
    \qquad\text{as }L\to\infty.
\end{equation*}
This contradicts \eqref{eq:b7-I-upper}. Hence $M$ is compact.
\end{proof}

\appendix   
\section{The Critical Case in Dimension Five}\label{sec:endpoint}

Theorem~\ref{thm:cmc5} requires the weighted bi-Ricci curvature condition \eqref{eq:strict_spec} with a fixed constant $\alpha \in (4/5,1)$. The following example shows that compactness can fail at the limiting value $\alpha=1$.

\begin{proposition}\label{prop:example}
There exists a a complete connected two-sided, noncompact stable free boundary minimal hypersurface $M^5$  properly embedded in complete $6$--dimensional manifold $(N^6, \partial N)$ with bounded geometry and totally geodesic boundary, where $N$ satisfies
\[
  \Ric_N(\eta, \eta) = 4, \qquad \biRic_N(X, \eta) = 0 \quad \text{for every unit } X \in TM.
\]
Moreover, $\bigl(|A|^2 + \Ric_N(\eta,\eta)\bigr) = 4$ and $\Ric_M = -4g$.
\end{proposition}

\begin{proof}
Let $P = \{(x_1, x_2, x_3, x_4, y) : x_1 \ge 0, \, y > 0\}$ with the hyperbolic metric $g_P = y^{-2}(dx_1^2 + \dots + dx_4^2 + dy^2)$ (a closed geodesic half-space in $\Hy^5$). We let
\[
  \begin{multlined}
    f(r) = \frac{4}{5} + \frac{1}{5}\cos(2r), \\
    (N, g_N) = \big(\R \times P, \, dr^2 + f(r)^2 g_P\big), \qquad M = \{0\} \times P.
  \end{multlined}
\]
Since $3/5 \le f \le 1$, $(N, g_N)$ is complete. Extend this metric to $(\widehat{N}, \hat{g}) = (\R \times \Hy^5, dr^2 + f(r)^2 g_{\Hy^5})$, hence the isometries of $\Hy^5$ together with $r \mapsto r + \pi$ act cocompactly on $\widehat{N}$, giving bounded geometry. Reflection across $x_1 = 0$ is an isometry fixing $\partial N$, so $A_{\partial N} = 0$. The isometries of $\Hy^5$ preserving $P$, together with $r\mapsto r+\pi$, act cocompactly on $\partial N$, giving a uniform normal collar by the tubular neighborhood theorem.

At $r = 0$, we have $f(0) = 1$, $f'(0) = 0$ and $f''(0) = -4/5$. Thus $M = \{0\} \times P$ has unit normal $\eta = \partial_r$, induced metric $g_P$, vanishing second fundamental form $A = (f'(0)/f(0))g_P = 0$, and meets $\partial N$ orthogonally. The warped-product curvature formulas at $r = 0$ give
\[
  \Sec_N(\partial_r, X) = -\frac{f''(0)}{f(0)} = \frac{4}{5}, \qquad \Sec_N(X, Y) = \frac{-1 - f'(0)^2}{f(0)^2} = -1,
\]
for orthonormal $X, Y \in TP$, whence $\Ric_N(\eta, \eta) = 4$, $\Ric_N(X, X) = -16/5$, and $\biRic_N(X, \eta) = -16/5 + 4 - 4/5 = 0$. We also have $\bigl(|A|^2 + \Ric_N(\eta,\eta)\bigr) = 4$ and $\Ric_M = -4g$.

To verify stability, set $u = y^2 > 0$ on $P$. In upper half-space coordinates, $\Delta_P u = y^2(\sum_{i=1}^4 \partial_{x_i}^2 + \partial_y^2)u - 3y\partial_y u = -4u$, and $\partial_\nu u = -y\partial_{x_1} u = 0$ on $\partial P = \{x_1 = 0\}$. For any $\varphi \in C^\infty_c(P)$, integrating the identity $|\nabla \varphi|^2 = u^2 |\nabla(\varphi/u)|^2 + \langle \nabla u, \nabla(\varphi^2/u) \rangle$ by parts gives
\[
  \int_P \big(|\nabla \varphi|^2 - 4\varphi^2\big) = \int_P u^2 \left|\nabla\!\left(\frac{\varphi}{u}\right)\right|^2 \ge 0.
\]
Thus $M$ is a stable noncompact hypersurface and $M$ realizes the limiting relation $\Ric_M + \bigl(|A|^2 + \Ric_N(\eta,\eta)\bigr)g = 0$ (so $\Ric_M + \alpha\bigl(|A|^2 + \Ric_N(\eta,\eta)\bigr)g < 0$ for every $\alpha < 1$).
\end{proof}
 
\begin{Ackn}
The authors would like to express sincere gratitude to their advisor, Professor Chao Xia, for his continuous support, encouragement and invaluable guidance throughout this work.
\end{Ackn}
\begin{AI}
The research ideas and proof strategies presented in this paper were developed by the authors. During the preparation of this manuscript, the authors used Chat GPT--6.2 to assist with intermediate calculations, technical checks, and the refinement of the mathematical exposition
and English language. The authors independently verified all mathematical arguments and calculations, reviewed and revised the manuscript, and take full responsibility for its content and results.
\end{AI}


\begin{thebibliography}{99}

\bibitem{CCM26}
X.~Cabr\'e, G.~Catino, L.~Mari, P.~Mastrolia and A.~Roncoroni,
\emph{Gradient estimates for the Green kernel under spectral Ricci bounds, and the stable Bernstein theorem in $\R^4$},
arXiv:2604.14393, 2026.

\bibitem{CSZ97}
H.-D.~Cao, Y.~Shen and S.~Zhu,
\emph{The structure of stable minimal hypersurfaces in $\R^{n+1}$},
Math. Res. Lett. \textbf{4} (1997), no.~5, 637--644.
\bibitem{CF20}
A. Carlotto and G. Franz, \emph{Inequivalent complexity criteria for free boundary minimal surfaces}, Adv. Math. \textbf{373} (2020), Paper No. 107322. 68pp.
\bibitem{CMR24}
G.~Catino, P.~Mastrolia and A.~Roncoroni,
\emph{Two rigidity results for stable minimal hypersurfaces},
Geom. Funct. Anal. \textbf{34} (2024), 1--18.
\bibitem{CMMR24}
G.~Catino, L.~Mari, P.~Mastrolia and A.~Roncoroni,
\emph{Criticality, splitting theorems under spectral Ricci bounds and the topology of stable minimal hypersurfaces},
arXiv:2412.12631, 2024.


\bibitem{Che06}
X.~Cheng,
\emph{On constant mean curvature hypersurfaces with finite index},
Arch. Math. (Basel) \textbf{86} (2006), no.~4, 365--374.
\bibitem{ChodoshLi}
O.~Chodosh and C.~Li,
\emph{Stable anisotropic minimal hypersurfaces in $\R^4$},
Forum Math. Pi {\bf{11}} (2023), Paper No. e3, 22pp.
\bibitem{CL24}
O.~Chodosh and C.~Li,
\emph{Stable minimal hypersurfaces in $\R^4$},
Acta Math. \textbf{233} (2024), 1--31.

\bibitem{CLMS26}
O.~Chodosh, C.~Li, P.~Minter and D.~Stryker,
\emph{Stable minimal hypersurfaces in $\R^5$},
Ann. of Math. (2) \textbf{204} (2026), no.~1, 423--453.

\bibitem{CLS26}
O.~Chodosh, C.~Li and D.~Stryker,
\emph{Complete stable minimal hypersurfaces in positively curved $4$-manifolds},
J. Eur. Math. Soc. \textbf{28} (2026), no.~4, 1457--1487.
\bibitem{doCarmoPeng}
M.~do Carmo and C.~K.~Peng,
\emph{Stable complete minimal surfaces in $\R^3$ are planes},
Bull. Amer. Math. Soc. (N.S.) 1 (1979), 903--906.
\bibitem{Deng2011}
Q. Deng, \emph{Complete hypersurfaces with constant mean curvature and finite index in hyperbolic spaces}, Acta Math. Sci. Ser. B Engl. Ed. \textbf{31} (2011), no. 1, 353--360.

\bibitem{FCS80}
D. Fischer-Colbrie and R. Schoen, {\sl The structure of complete stable minimal surfaces in 3-manifolds of nonnegative scalar curvature}, Commun. Pure Appl. Math., {\bf{33}},~1980, 199-211.
\bibitem{GT83}
D.~Gilbarg and N.~S.~Trudinger,
\emph{Elliptic Partial Differential Equations of Second Order}, 2nd ed.,
Springer-Verlag, Berlin, 1983.
\bibitem{Hong-Li-Wang}
H.~Hong, H. Li and G. Wang, \emph{The stable Bernstein theorem in $\mathbb{R}^{7}$}, arXiv:2609.15720, 2026. 
\bibitem{HongWangRadial}
H.~Hong and G.~Wang,
\emph{Mixed radial volume comparison under spectral Ricci bounds},
arXiv:2609.02430.
\bibitem{HW26}
H.~Hong and Y.~Wu,
\emph{Stable free boundary minimal hypersurfaces in $\B^5$ and $\B^6$},
arXiv:2608.14037, 2026.
\bibitem{Hu-Xu-Zhang2025}
Q. Hu, G. Xu and S. Zhang, The Sharp Diameter Bound of Stable Minimal Surfaces, J. Geom. Anal. \textbf{35},(2025), Paper No. 197.
\bibitem{LR1989}
F.Lopez and A.Ros, \emph{Complete minimal surfaces with index one and stable constant mean curvature surfaces},
Comm. Math. Helvetici. \textbf{64} (1989), 34–43.
\bibitem{LT92}
P.~Li and L.-F.~Tam,
\emph{Harmonic functions and the structure of complete manifolds},
J. Differential Geom. \textbf{35} (1992), no.~2, 359--383.
\bibitem{LW01}
P.~Li and J.~Wang,
\emph{Complete manifolds with positive spectrum},
J. Differential Geom. \textbf{58} (2001), no.~3, 501--534.
\bibitem{LiXia}
J.~Li and C.~Xia,
\emph{Stable anisotropic minimal hypersurfaces in $\R^5$ and $\R^6$},
J. Geom. Anal. {\bf{36}} (2026), no.~9, Paper No.~312.
\bibitem{LY86}
P.~Li and S.-T.~Yau,
\emph{On the parabolic kernel of the Schr\"odinger operator},
Acta Math. \textbf{156} (1986), no.~3--4, 153--201.

\bibitem{Maz24}
L.~Mazet,
\emph{Stable minimal hypersurfaces in $\R^6$},
arXiv:2405.14676, 2024.
\bibitem{Mir26}
I. Miranda, \emph{Finite index constant mean curvature hypersurfaces in low dimensions}, arXiv:2604.06141(2026).

\bibitem{Pogorelov}
A.~V.~Pogorelov,
\emph{On the stability of minimal surfaces},
Soviet Math. Dokl. {\bf{24}} (1981), 274--276.

\bibitem{SY76}
R.~Schoen and S.-T.~Yau,
\emph{Harmonic maps and the topology of stable hypersurfaces and manifolds with non-negative Ricci curvature},
Comment. Math. Helv. \textbf{51} (1976), 333--341.
\bibitem{SY79a}
R.~Schoen and S.-T.~Yau,
\emph{On the structure of manifolds with positive scalar
curvature},
Manuscripta Math. \textbf{28} (1979), 159--183.

\bibitem{SY79b}
R.~Schoen and S.-T.~Yau,
\emph{Existence of incompressible minimal surfaces and the
topology of three dimensional manifolds with non-negative
scalar curvature},
Ann. of Math. (2) \textbf{110} (1979), 127--142.

\bibitem{SY83}
R.~Schoen and S.-T.~Yau,
\emph{The existence of a black hole due to condensation
of matter},
Comm. Math. Phys. \textbf{90} (1983), 575--579.
\bibitem{SY96}
Y.~Shen and R.~Ye,
\emph{On stable minimal surfaces in manifolds of positive bi-Ricci curvatures},
Duke Math. J. \textbf{85} (1996), no.~1, 109--116.
\bibitem{Wang26}
Z.~Wang,
\emph{Finite index constant mean curvature hypersurfaces
in space forms of dimension at most seven},
arXiv:2609.19120 (2026).
\bibitem{Wu23}
Y.~Wu,
\emph{Free boundary stable minimal hypersurfaces in positively curved $4$-manifolds},
arXiv:2308.08103v3, 2026.

\bibitem{Wu25}
Y.~Wu,
\emph{Rigidity of complete free boundary minimal hypersurfaces in convex NNSC manifolds},
arXiv:2504.20585, 2025.
\bibitem{YZ26}
Z.~Yan and X.~Zhu, \emph{Nonnegative Ricci curvature and uniformly convex boundary forces compactness}, arXiv:2605.31477, 2026.
\end{thebibliography}
\end{document}